\documentclass[11pt,leqno,twoside]{amsart}
\usepackage[T1]{fontenc}
\usepackage{amsmath,amssymb,mathtools}
\usepackage{lmodern}
\usepackage{mathptmx}
\usepackage[margin=1.2in]{geometry}
\usepackage{microtype}
\usepackage[colorlinks=true,linkcolor=blue,citecolor=blue,urlcolor=blue]{hyperref}

\newtheorem{theorem}{Theorem}[section]
\newtheorem{corollary}[theorem]{Corollary}
\newtheorem{lemma}[theorem]{Lemma}
\newtheorem{proposition}[theorem]{Proposition}
\theoremstyle{definition}

\newtheorem{example}[theorem]{Example}
\theoremstyle{remark}
\newtheorem{remark}[theorem]{Remark}
\numberwithin{equation}{section}
\newcommand{\C}{\mathbb{C}}
\newcommand{\R}{\mathbb{R}}
\newcommand{\Q}{\mathbb{Q}}
\newcommand{\Z}{\mathbb{Z}}
\newcommand{\IH}{\mathrm{IH}}
\newcommand{\Span}{\mathrm{span}}
\newcommand{\sgn}{\mathrm{sign}}
\newcommand{\D}{\mathbf{D}}

\begin{document}
\title{Signature of complete toric varieties}

\author{Lauren\c{t}iu Maxim}
\address{Department of Mathematics, University of Wisconsin-Madison, 480 Lincoln Drive, Madison WI 53706-1388, USA, \newline and \newline  Institute of Mathematics of the Romanian Academy, P.O. Box 1-764, 70700 Bucharest, ROMANIA}
\email{maxim@math.wisc.edu}

\dedicatory{Dedicated to the memory of Professor L\^e D\~ung Tr\'ang.}

\begin{abstract}
We deduce the signature formula for complete toric varieties from
the projective case by applying the decomposition theorem of
de Cataldo, Migliorini and Musta\c{t}\u{a} to a projective toric resolution. We prove a local Hodge index theorem for
the graded multiplicity space associated with each orbit closure,
expressing the signature of its middle pairing as the value at
$-1$ of the corresponding local $h$-polynomial.
The resulting formula for the signature of the resolution yields,
by induction on dimension, an expression for the signature of
the original variety in terms of Stanley's $g$-polynomials.
\end{abstract}

\date{\today}
\maketitle

\section{Introduction}

Let $X_\Sigma$ be the complex toric variety associated with a complete
rational fan $\Sigma$ of dimension $n$. For a toric resolution
$f:\widehat X=X_{\widehat\Sigma}\to X_\Sigma$, the decomposition theorem of de Cataldo,
Migliorini and Musta\c{t}\u{a} \cite{dCMM} expresses the cohomology
of $\widehat X$ as a direct sum of shifted copies of the intersection
cohomology of the orbit closures in $X_\Sigma$. In this note we
show that, for a projective resolution, the multiplicities in this
decomposition can also be used to express the signature of $\widehat X$
in terms of the Goresky--MacPherson signatures of these orbit closures.

For a complete toric variety $X_\Sigma$ of complex dimension $n$,
the intersection pairing on the middle intersection cohomology
group $\IH^n(X_\Sigma;\R)$ is nondegenerate by Poincar\'e duality.
For even $n$, this pairing is symmetric and its signature is the
Goresky--MacPherson signature $\sgn(X_\Sigma)$ of $X_\Sigma$.
For odd $n$, the pairing is skew-symmetric and the signature
is zero by convention. In fact, for complete toric varieties
the intersection cohomology vanishes in all odd degrees, e.g., see \cite{BBFKeq}.

Our first aim is to deduce the identity
\begin{equation}\label{mainf}
 \sgn(X_\Sigma)=\sum_{p=0}^n(-1)^p
                  \dim_{\Q}\IH^{2p}(X_\Sigma;\Q)
\end{equation}
for arbitrary complete toric varieties from the projective case
\cite[Section~1, (1.7)--(1.8)]{MS}. We then express the right-hand
side in terms of the face lattices of the cones of $\Sigma$.
Specifically, if $g_\sigma(t)$ is Stanley's $g$-polynomial of
a hyperplane section of the cone $\sigma$, with $g_0(t)=1$,
then the Goresky--MacPherson signature of $X_\Sigma$ is computed by
\begin{equation}\label{sf}
 \sgn(X_\Sigma)=\sum_{\sigma\in\Sigma}
            (-2)^{n-\dim\sigma}g_\sigma(-1).
\end{equation}

For projective toric varieties, the author and Sch\"urmann
obtained formula \eqref{sf} by combining a characteristic class
calculation with the Hodge index theorem
\cite[Examples~5.8 and~6.7]{MS}. Since their formula for the
intersection Hirzebruch class holds for any toric variety
\cite[Corollary~5.7]{MS}, their argument extends to complete toric
varieties in view of the compact Hodge index theorem of
 \cite[(6)]{FPS}
(see also \cite[Corollary~4.29(c)]{AMS} for a characteristic class
version of this result). Our interest in a different proof of
\eqref{sf} stems from the analogous problem for nonrational complete
fans, where the characteristic class methods of \cite{MS} are no
longer available. With this generalization in mind, we deduce
\eqref{sf} for complete toric varieties from the projective case
by an argument based on the decomposition theorem and the relative
Hodge--Riemann relations, both of which have combinatorial
counterparts.

To carry out this strategy, we choose a toric resolution
$f:\widehat X=X_{\widehat\Sigma}\to X_\Sigma$ with $\widehat X$ projective. 
For each cone $\sigma\in\Sigma$, let
$V(\sigma)$ denote the corresponding orbit closure, of complex
codimension $d_\sigma=\dim\sigma$. By the toric decomposition
theorem \cite{dCMM}, we have
\[
 H^k(\widehat X;\R)\simeq
 \bigoplus_{\sigma\in\Sigma}\bigoplus_{j\ge0}
 K_\sigma^{2j}\otimes_\R\IH^{k-2j}(V(\sigma);\R),
\]
where $\dim_\R K_\sigma^{2j}$ is the multiplicity of the intersection
complex of $V(\sigma)$ in perverse degree $2j-d_\sigma$ of the
direct image of the intersection complex of $\widehat X$.

The main ingredient in our proof is a local Hodge index theorem
for the graded multiplicity spaces $K_\sigma^\bullet$. More
specifically, for even $d_\sigma$, the self-duality of the intersection complex of 
$\widehat X$ induces a nondegenerate symmetric bilinear form
$B_\sigma$ on $K_\sigma^{d_\sigma}$, whose signature we compute in
Proposition~\ref{prop7} by means of the relative Hard Lefschetz
theorem and the relative Hodge--Riemann relations. For odd
$d_\sigma$, the middle multiplicity space $K_\sigma^{d_\sigma}$
vanishes. In either case, we show that
\[
 \sgn(K_\sigma^{d_\sigma},B_\sigma)
 =\sum_{j\ge0}(-1)^j\dim_\R K_\sigma^{2j}
 =\lambda_{f,\sigma}(-1),
\]
where
\[
 \lambda_{f,\sigma}(t)=
 \sum_{j\ge0}\dim_\R K_\sigma^{2j}\,t^j
\]
is, for $\sigma\ne0$, the local $h$-polynomial of the subdivision
induced by $\widehat\Sigma$ on a hyperplane section of $\sigma$
(see Remark~\ref{rem2}). For the zero cone, $\lambda_{f,0}(t)=1$.

Together with the compatibility of the decomposition theorem
with Verdier duality, the local Hodge index theorem leads to
the following signature formula for the resolution
\[
 \sgn(\widehat X)=\sgn(X_\Sigma)+
 \sum_{0\ne\sigma\in\Sigma}
 \lambda_{f,\sigma}(-1)\,\sgn(V(\sigma)).
\]
On the other hand, the above cohomological decomposition implies
the same identity with each signature replaced by the alternating
sum of the even intersection cohomology Betti numbers of the
corresponding variety. Since $\widehat X$ is projective and the
proper orbit closures of $X_\Sigma$ are complete toric varieties
of smaller dimension, formula \eqref{mainf} follows by induction
on dimension. In fact, as we explain in Subsection~\ref{sec:singular}, the smoothness of
$\widehat X$ is unnecessary. Any refinement $\widehat\Sigma$
of $\Sigma$ with $\widehat X$ projective suffices, provided
we replace the ordinary cohomology of $\widehat X$ by its
intersection cohomology (see Proposition \ref{prop9}). 
In Subsection~\ref{sec:polynomials} we use this
result to derive the signature formula \eqref{sf} in terms of
Stanley's $g$-polynomials.

Our signature formula for the resolution is closely related to
the signature formula for stratified maps of Cappell--Shaneson
\cite{CS} and its Hodge-theoretic counterpart in
\cite{CMS}. In the special case of a semismall
resolution, the local Hodge index theorem recovers the definiteness
of the intersection form associated with a relevant stratum of
codimension $2j$, with sign $(-1)^j$, as proved by de Cataldo--Migliorini in \cite[Corollary~2.1.14]{dCM}.

The geometric approach developed in this note also suggests how
to extend the signature formula of Bressler--Robayo Bargans
\cite[Theorem~6.3]{BRB} from complete simplicial fans to arbitrary
complete fans, including nonrational ones. We pursue this idea in
the companion paper \cite{MWF}, where we use the relative
Hodge--Riemann relations for projective subdivisions of fans,
proved by Karu \cite{KaruRel}, to obtain a combinatorial
analogue of the local Hodge index theorem in Proposition~\ref{prop7}.
We emphasize that the proof of \eqref{sf} in the present paper
is entirely geometric and does not rely on Karu's results.

\subsection{Acknowledgments} The author would like to dedicate this work to the memory of Professor L\^e D\~ung Tr\'ang, whose significant contributions
to mathematics, generosity, wisdom, and lasting influence on our community will continue
to inspire us and future generations. The author acknowledges support from the Simons
Foundation (award MPS-TSM-00007095).

\section{From projective to complete toric varieties}\label{sec:geometry}

Let $N$ be a lattice of rank $n$ and let $\Sigma$ be a complete rational
fan in $N_\R=N\otimes_{\mathbb Z}\R$. Completeness means that the cones cover $N_\R$, and rationality means that their rays have lattice generators. Consider the complex toric
variety $X=X_\Sigma$ associated to $\Sigma$. A cone $\sigma$ of dimension
$d_\sigma$ corresponds
to a torus orbit $O_\sigma\simeq(\C^*)^{n-d_\sigma}$. Its closure
$V(\sigma)=\overline{O_\sigma}$ consists of the orbits $O_\tau$ for
which $\sigma$ is a face of $\tau$. We denote this face relation by
$\sigma\preceq\tau$ and use $\sigma\prec\tau$ for a proper face.
In particular, the orbit $O_0$ of the zero cone is the dense torus and
$V(0)=X$. The fan of $V(\sigma)$ is the \emph{quotient star}
\[
 \Sigma_\sigma=\{\tau/\sigma:\sigma\preceq\tau\in\Sigma\},
\]
where $\tau/\sigma$ denotes the image of $\tau$ in $N_\R/\Span(\sigma)$.
Thus $V(\sigma)$ is itself a complete toric variety of dimension
$n-d_\sigma$.

For an irreducible complex algebraic variety $Z$ we let $\mathrm{IC}_Z$ denote its intersection complex with rational coefficients, normalized on the smooth locus  by
$\mathrm{IC}_Z|_{Z_{\rm reg}}=\mathbb Q_{Z_{\rm reg}}[\dim Z]$.
We also consider $\mathrm{IC}'_Z=\mathrm{IC}_Z[-\dim Z]$, whose 
restriction to the smooth locus is $\mathbb Q$ in degree zero, and with
hypercohomology  $\mathbb H^k(Z,\mathrm{IC}'_Z)=\IH^k(Z)$, the intersection cohomology of $Z$.

\medskip

Let $\Sigma$ be a complete rational fan of dimension $n$ as above.
It is well known that the intersection cohomology of the
associated toric variety $X_\Sigma$ vanishes in odd degrees
(see, e.g., \cite{BBFKeq}). Indeed, by the decomposition theorem,
$\IH^\bullet(X_\Sigma;\mathbb Q)$ is a direct summand of the
ordinary cohomology of any toric resolution of $X_\Sigma$, and
the latter vanishes in odd degrees since the resolution is a
smooth complete toric variety \cite[Theorem~10.8]{Dan}.
The $h$-polynomial of $\Sigma$ is defined by
\[
 h_\Sigma(t)=\sum_{p=0}^n
     \dim_{\mathbb Q}\IH^{2p}(X_\Sigma;\mathbb Q)\,t^p.
\]
By Poincar\'e duality for intersection cohomology, the middle
intersection pairing
\[
 B_{X_\Sigma}\colon
 \IH^n(X_\Sigma;\R)\times\IH^n(X_\Sigma;\R)\longrightarrow\R
\]
is nondegenerate. For even $n$, this pairing is symmetric, and
we denote its signature by $\sgn(X_\Sigma)$. For odd $n$, the
middle intersection cohomology group vanishes, so
$\sgn(X_\Sigma)=0$.

Our first result expresses the signature of a complete toric
variety in terms of the $h$-polynomial of its fan.

\begin{theorem}\label{thm1}
For every complete rational fan $\Sigma$ of dimension $n$ with associated toric variety $X_\Sigma$, we have
\begin{equation}\label{eq1}
 \sgn(X_\Sigma)=h_\Sigma(-1)
 =\sum_{p=0}^n(-1)^p\dim_{\mathbb Q}\IH^{2p}(X_\Sigma;\mathbb Q).
\end{equation}
\end{theorem}

For odd $n$, the assertion follows immediately from Poincar\'e
duality, since the terms indexed by $p$ and $n-p$ in the
alternating sum cancel in pairs.


\subsection{The summands over the orbit closures}
By the toric Chow lemma and resolution of singularities we can choose a
refinement $\widehat\Sigma$ of $\Sigma$ in the same lattice $N$
such that the induced birational toric morphism
\[
 f:\widehat X=X_{\widehat\Sigma}\longrightarrow X_\Sigma
\]
is projective and $\widehat X$ is smooth and quasi-projective, see \cite[Theorem 2]{Shu} or \cite[Proposition~2.8 and Remark~2.9]{dCMM}. 
Since $X_\Sigma$ is complete, so is $\widehat X$, which is
therefore projective. Note that $f$ restricts to the identity
on the dense torus.

By the toric decomposition theorem of de Cataldo--Migliorini--Musta\c{t}\u{a} \cite[Theorem~5.1]{dCMM}, there exist nonnegative
integers $s_{\sigma,b}$, with $\sigma\in\Sigma$ and $b\in\mathbb Z$,
such that
\[
 \begin{aligned}
 {}^p\mathcal H^b(Rf_*\mathrm{IC}_{\widehat X})
   &\simeq\bigoplus_{\sigma\in\Sigma}
       \bigl(\mathrm{IC}_{V(\sigma)}\bigr)^{\oplus s_{\sigma,b}},\\
 Rf_*\mathrm{IC}_{\widehat X}
   &\simeq\bigoplus_{b\in\mathbb Z}\bigoplus_{\sigma\in\Sigma}
       \bigl(\mathrm{IC}_{V(\sigma)}[-b]\bigr)^{\oplus s_{\sigma,b}}, 
 \end{aligned}
\]
with ${}^p\mathcal H^b$ denoting perverse cohomology.
In particular, all local systems appearing in the decomposition
are constant, and the integer $s_{\sigma,b}$ counts the number of copies of
$\mathrm{IC}_{V(\sigma)}$ in perverse degree $b$. Moreover, $s_{\sigma,b}=0$ whenever $d_\sigma+b$ is odd. 
Here we regard
each intersection complex as a complex on $X$ via the closed
inclusion $V(\sigma)\hookrightarrow X$. The multiplicities $s_{\sigma,b}$ are uniquely determined, but the decomposition of $Rf_*\mathrm{IC}_{\widehat X}$ into the direct
sum of its shifted perverse cohomology sheaves is in general
noncanonical.

Shifting all terms in the second decomposition by $[-n]$, and using that $\widehat X$ is smooth and $\dim V(\sigma)=n-d_\sigma$, we have
\[
 \mathrm{IC}_{\widehat X}[-n]=\mathbb Q_{\widehat X},\quad
 \mathrm{IC}_{V(\sigma)}[-b-n]
   =\mathrm{IC}'_{V(\sigma)}[\,\dim V(\sigma)-b-n\,]
   =\mathrm{IC}'_{V(\sigma)}[-(d_\sigma+b)].
\]
By the parity condition on the multiplicities $s_{\sigma,b}$,
only even shifts occur. For each $\sigma\in\Sigma$, we therefore
reindex the sum over $b$ by $2j=d_\sigma+b$ and obtain
\begin{equation}\label{eq2}
 Rf_*\mathbb Q_{\widehat X}\simeq
 \bigoplus_{\sigma\in\Sigma}\bigoplus_{j\in\mathbb Z}
 \bigl(\mathrm{IC}'_{V(\sigma)}[-2j]\bigr)^{\oplus s_{\sigma,2j-d_\sigma}}.
\end{equation}
We can rewrite
\[
 \bigl(\mathrm{IC}'_{V(\sigma)}[-2j]\bigr)^{\oplus s_{\sigma,2j-d_\sigma}} \simeq  \mathrm{IC}'_{V(\sigma)}[-2j]\otimes_{\mathbb Q}\mathbb Q^{\oplus s_{\sigma,2j-d_\sigma}},
\]
and set
\[\mathbb Q^{\oplus s_{\sigma,2j-d_\sigma}} =: K_\sigma^{2j}.\]
In this tensor product, $K_\sigma^{2j}$ lies in cohomological
degree zero, since the shift $[-2j]$ already appears on the
intersection complex. To explain the superscript $2j$, fix a
point $x_\sigma\in O_\sigma$. Since the stalk of
$\mathrm{IC}'_{V(\sigma)}$ at $x_\sigma$ is $\mathbb Q$ in
degree zero, we have
\[
 \bigl(\mathrm{IC}'_{V(\sigma)}[-2j]\otimes_{\mathbb Q}
 K_\sigma^{2j}\bigr)_{x_\sigma}
 \simeq \mathbb Q[-2j]\otimes_{\mathbb Q}K_\sigma^{2j}
 \simeq K_\sigma^{2j}[-2j].
\]
Thus $K_\sigma^{2j}$ occurs in degree $2j$ of the stalk
cohomology. By proper base change,
\[
 \mathcal H^{2j}(Rf_*\mathbb Q_{\widehat X})_{x_\sigma}
 \simeq H^{2j}(f^{-1}(x_\sigma);\mathbb Q).
\]
Hence a choice of the isomorphism in \eqref{eq2} identifies
the multiplicity space $K_\sigma^{2j}$ with a direct summand of
$H^{2j}(f^{-1}(x_\sigma);\mathbb Q)$.
In particular, $K_\sigma^{2j}=0$ for $j<0$.

Since $f$ restricts to the identity on the dense torus $T=O_0$
and $V(0)=X$ is the only orbit closure meeting $T$, the
restriction of \eqref{eq2} to $T$ becomes
\[
 \mathbb Q_T\simeq
 \bigoplus_{j\in\mathbb Z}\mathbb Q_T[-2j]^{\oplus s_{0,2j}}.
\]
Comparing cohomology sheaves in each degree, we obtain
$s_{0,0}=1$ and $s_{0,b}=0$ for $b\ne0$.

Taking degree-$k$ hypercohomology in \eqref{eq2}, we obtain an
isomorphism of rational vector spaces
\begin{equation}\label{eq3}
 H^k(\widehat X;\mathbb Q)\simeq
 \bigoplus_{\sigma\in\Sigma}\bigoplus_{j\ge0}
 \IH^{k-2j}(V(\sigma);\mathbb Q)\otimes_{\mathbb Q}
 K_\sigma^{2j}.
\end{equation}
The same argument applies in the case when $\widehat X$ is simplicial, since 
a simplicial toric variety is a rational homology manifold and
therefore $\mathrm{IC}'_{\widehat X}=\mathbb Q_{\widehat X}$.

For each $\sigma\in\Sigma$, let
\[
 K_\sigma:=\bigoplus_{j\ge0}K_\sigma^{2j}
\]
be the corresponding graded multiplicity space, with $K_\sigma^{2j}$ in degree $2j$
and zero in odd degrees. Thus
$\dim_{\mathbb Q}K_\sigma^{2j}=s_{\sigma,2j-d_\sigma}$.
When working over $\R$, we use the same notation for
$K_\sigma\otimes_{\mathbb Q}\R$.
The polynomial recording these multiplicities is
\begin{equation}\label{eq4}
 \lambda_{f,\sigma}(t)=\sum_{j\ge0}s_{\sigma,2j-d_\sigma}\,t^j.
\end{equation}
In particular, $\lambda_{f,0}(t)=1$.

Taking dimensions in \eqref{eq3} with $k=2p$, we obtain
\[
 \dim H^{2p}(\widehat X;\mathbb Q)=
 \sum_{\sigma\in\Sigma}\sum_{j\ge0}s_{\sigma,2j-d_\sigma}\,
       \dim\IH^{2(p-j)}(V(\sigma);\mathbb Q).
\]
We multiply both sides by $t^p$ and sum over $p\ge0$.
Since $\widehat X$ is smooth, the left-hand side becomes
$h_{\widehat\Sigma}(t)$. On the right-hand side, for fixed
$\sigma$ and $j$, the terms with $p<j$ vanish. Reindexing by
$q=p-j$ and using $V(\sigma)=X_{\Sigma_\sigma}$, we obtain
\[
 \sum_{p\ge0}\dim\IH^{2(p-j)}(V(\sigma);\mathbb Q)t^p
 =t^j\sum_{q\ge0}\dim\IH^{2q}(V(\sigma);\mathbb Q)t^q
 =t^j h_{\Sigma_\sigma}(t).
\]
Hence, by \eqref{eq4},
\[
 h_{\widehat\Sigma}(t)=
 \sum_{\sigma\in\Sigma}\lambda_{f,\sigma}(t)h_{\Sigma_\sigma}(t).
\]
Since $\lambda_{f,0}(t)=1$ and $\Sigma_0=\Sigma$, the contribution
of the zero cone is $h_\Sigma(t)$. We have thus proved the following.

\begin{proposition}\label{prop8}
Let $f\colon \widehat X=X_{\widehat\Sigma}\to X_\Sigma$ be a projective  toric resolution
of a complete toric variety $X_\Sigma$. Then
\begin{equation}\label{eq5}
 h_{\widehat\Sigma}(t)=h_\Sigma(t)+
    \sum_{0\ne\sigma\in\Sigma}
          \lambda_{f,\sigma}(t)h_{\Sigma_\sigma}(t),
\end{equation}
where the multiplicity polynomials $\lambda_{f,\sigma}(t)$
are defined by \eqref{eq4}.
\end{proposition}

\begin{remark}
In fact, formula \eqref{eq5} holds for any toric resolution.
We will use the projectivity of $f$ in the proof of the local
Hodge index formula (Proposition~\ref{prop7}) in order to apply
the relative Hard Lefschetz theorem and the relative
Hodge--Riemann relations.
\end{remark}


\subsection{The intersection pairings}
We now work with real coefficients. Let
$\mathcal K=Rf_*\mathrm{IC}_{\widehat X}$. In the notation of
the previous subsection,
\[
 {}^p\mathcal H^b(\mathcal K)\simeq
 \bigoplus_{\sigma\in\Sigma}
 \mathrm{IC}_{V(\sigma)}\otimes_\R K_\sigma^{d_\sigma+b},
 \quad \dim_\R K_\sigma^{d_\sigma+b}=s_{\sigma,b}.
\]
Let $\epsilon_{\widehat X}$ denote the standard self-duality of
$\mathrm{IC}_{\widehat X}$. Since $f$ is proper, Verdier duality
commutes with $Rf_*$, so we obtain the self-duality
\[
 S\colon\mathcal K=Rf_*\mathrm{IC}_{\widehat X}
 \xrightarrow{Rf_*(\epsilon_{\widehat X})}
 Rf_*\mathbb D_{\widehat X}\mathrm{IC}_{\widehat X}
 \overset{\sim}{\longrightarrow} \mathbb D_X\mathcal K.
\]
Hence, by applying the perverse cohomology functor, $S$ induces
the isomorphisms
\[
 \phi_b\colon{}^p\mathcal H^b(\mathcal K)
 \xrightarrow{{}^p\mathcal H^b(S)}
 {}^p\mathcal H^b(\mathbb D_X\mathcal K)
 \overset{\sim}{\longrightarrow}
 \mathbb D_X\bigl({}^p\mathcal H^{-b}(\mathcal K)\bigr).
\]

In the category of real perverse sheaves on $X$,
\[
 \operatorname{Hom}\bigl(\mathrm{IC}_{V(\sigma)},
                         \mathbb D_X\mathrm{IC}_{V(\tau)}\bigr)
 \simeq
 \begin{cases}
 \R,&\sigma=\tau,\\
 0,&\sigma\ne\tau .
 \end{cases}
\]
On the diagonal, $1\in\R$ corresponds to the standard intersection
self-duality. Indeed, an endomorphism acts by a scalar on the rank-one
constant local system on $O_\sigma$, hence by the same scalar on its
intermediate extension. For $\sigma\ne\tau$, any nonzero morphism between these two simple
perverse sheaves would be an isomorphism, which would imply
$V(\sigma)=V(\tau)$, contradicting the orbit-cone correspondence.

Combining this observation with the perverse decomposition above,
we obtain 
\[
 \begin{aligned}
 \operatorname{Hom}\bigl(\mathrm{IC}_{V(\sigma)},{}^p\mathcal H^b(\mathcal K)\bigr)
 \simeq \operatorname{End}(\mathrm{IC}_{V(\sigma)})\otimes_{\R}K_\sigma^{d_\sigma+b}\simeq K_\sigma^{d_\sigma+b}.
 \end{aligned}
\]

For $u\in K_\sigma^{d_\sigma+b}$, let $i_u$ be the morphism
\[
 i_u\colon \mathrm{IC}_{V(\sigma)}
 \xrightarrow{\,a\mapsto a\otimes u\,}
 \mathrm{IC}_{V(\sigma)}\otimes_{\R}K_\sigma^{d_\sigma+b}
\lhook\joinrel\longrightarrow {}^p\mathcal H^b(\mathcal K),
\]
where the second arrow is the inclusion of the summand supported on
$V(\sigma)$. In the same way, $v\in K_\tau^{d_\tau-b}$ defines
$i_v\colon\mathrm{IC}_{V(\tau)}\to{}^p\mathcal H^{-b}(\mathcal K)$
by $a\mapsto a\otimes v$ in the summand supported on $V(\tau)$.
To compute the pairing between these two copies, we consider the composition
\[
 \mathbb D_X(i_v)\circ\phi_b\circ i_u\colon
 \mathrm{IC}_{V(\sigma)}\longrightarrow
 \mathbb D_X\mathrm{IC}_{V(\tau)}.
\]
By the Hom calculation above, this morphism vanishes for
$\sigma\ne\tau$. For $\sigma=\tau$ it is a unique scalar multiple
of the standard self-duality
$\epsilon_\sigma\colon\mathrm{IC}_{V(\sigma)}
\xrightarrow{\sim}\mathbb D_X\mathrm{IC}_{V(\sigma)}$. We define
$B_\sigma(u,v)$ by
\[
 \mathbb D_X(i_v)\circ\phi_b\circ i_u
   =B_\sigma(u,v)\,\epsilon_\sigma .
\]
The left-hand side depends linearly on each of $u$ and $v$. On the summand supported on
$V(\sigma)$, $\phi_b$ is therefore the tensor product of
$\epsilon_\sigma$ with the linear map
\[
 K_\sigma^{d_\sigma+b}\longrightarrow (K_\sigma^{d_\sigma-b})^\vee,
 \quad u\longmapsto B_\sigma(u,-).
\]
Since both $\phi_b$ on this summand and $\epsilon_\sigma$ are
isomorphisms, this map is an isomorphism. Evaluating the functional
$B_\sigma(u,-)$ at $v$ yields the corresponding perfect pairing
\[
 \begin{aligned}
 B_\sigma\colon K_\sigma^{d_\sigma+b}\times K_\sigma^{d_\sigma-b}
      &\longrightarrow \R,\\
 (u,v)&\longmapsto B_\sigma(u,v).
 \end{aligned}
\]
Taking dimensions also proves $s_{\sigma,b}=s_{\sigma,-b}$.

For $\sigma=0$ and $b=0$, consider the dense torus $T=O_0$.
Since $f|_T=\mathrm{id}_T$, we have $\phi_0|_T=\epsilon_T$, the
standard self-duality of $\mathrm{IC}_T$. Under the identification
$K_0^0=\R$, the generator $1$ corresponds to
$i_1|_T=\mathrm{id}_{\mathrm{IC}_T}$. Restricting the defining
identity for $B_0(1,1)$ to $T$, we obtain
\[
 B_0(1,1)\,\epsilon_T
 =\mathbb D_T(\mathrm{id}_{\mathrm{IC}_T})
       \circ\epsilon_T\circ\mathrm{id}_{\mathrm{IC}_T}
 =\epsilon_T.
\]
Hence $B_0(1,1)=1$, and bilinearity implies $B_0(u,v)=uv$.


\begin{remark}[Pairings and self-duality isomorphisms]\label{rem3}
Let $Y$ be a complex algebraic variety and let
$a_Y\colon Y\to\mathrm{pt}$ denote the constant map to a point.
The dualizing complex of $Y$ is
\[
 \D_Y=\mathbb D_Y\R_Y\simeq a_Y^!\R.
\]
Let $D_c^b(Y;\R)$ denote the bounded derived category of
sheaves of real vector spaces on $Y$ with constructible
cohomology sheaves. For two complexes $\mathcal A$ and
$\mathcal B$ in $D_c^b(Y;\R)$, we use the tensor--Hom
adjunction
\[
 \operatorname{Hom}_{D_c^b(Y;\R)}
 (\mathcal A\otimes_\R\mathcal B,\D_Y)
 \simeq
 \operatorname{Hom}_{D_c^b(Y;\R)}
 (\mathcal A,\mathbb D_Y\mathcal B)
\]
to identify a pairing
$\beta\colon\mathcal A\otimes_\R\mathcal B\to\D_Y$
with its associated morphism
$\beta^\sharp\colon\mathcal A\to\mathbb D_Y\mathcal B$.
The pairing is called perfect if $\beta^\sharp$ is
an isomorphism. By naturality of the above adjunction, for
morphisms $u\colon\mathcal A'\to\mathcal A$ and
$v\colon\mathcal B'\to\mathcal B$, we have
\begin{equation}\label{ide6b}
 \bigl(\beta\circ(u\otimes v)\bigr)^\sharp
 =\mathbb D_Y(v)\circ\beta^\sharp\circ u.
\end{equation}

To simplify the notation, for a morphism
$\alpha\colon\mathcal F\to\mathbb D_Y(\mathcal F)$ we denote
by $\alpha^t$ the composition
\[
 \alpha^t\colon
 \mathcal F\xrightarrow{\mathrm{can}_{\mathcal F}}
 \mathbb D_Y^2(\mathcal F)
 \xrightarrow{\mathbb D_Y(\alpha)}
 \mathbb D_Y(\mathcal F),
\]
where $\mathrm{can}_{\mathcal F}$ is the canonical biduality
isomorphism. We call $\alpha^t$ the transpose of $\alpha$. In this notation, a self-duality isomorphism
$\alpha$ is symmetric if $\alpha^t=\alpha$ and
skew-symmetric if $\alpha^t=-\alpha$.

As explained in \cite[Section~3.2]{AMS}, if $\alpha$
corresponds under the above adjunction to a perfect pairing
$\beta$, then $\alpha^t$ corresponds to the pairing
$\beta\circ\iota$, where $\iota$ is the involution on
$\mathcal F\otimes_\R\mathcal F$ defined on homogeneous
local sections by
\[
 \iota(x\otimes y)=(-1)^{ij}y\otimes x,
 \quad x\in\mathcal F^i,\quad y\in\mathcal F^j.
\]
\end{remark}

\subsubsection{The middle intersection form}

Suppose that $n$ is even and let $X=X_\Sigma$. We first show
that the signature of $\widehat X$ is the signature of the
symmetric bilinear form on
$\mathbb H^0(X,{}^p\mathcal H^0(\mathcal K))$ induced by
the self-duality $\phi_0$.

For this purpose, we use the cobordism group $\Omega_{\R+}(X)$
of symmetric self-dual constructible complexes with real
coefficients, as in \cite[Section~3.2]{AMS}. Since $n$ is even,
the self-duality $S$ of
$\mathcal K=Rf_*\mathrm{IC}_{\widehat X}$ is symmetric.
The self-duality induced by $S$ on the zeroth perverse
cohomology of $\mathcal K$ is
\[
 \phi_0\colon{}^p\mathcal H^0(\mathcal K)
 \overset{\sim}{\longrightarrow}
 \mathbb D_X\bigl({}^p\mathcal H^0(\mathcal K)\bigr).
\]
Since the middle perversity is self-dual, it follows from
\cite[Example~6.6]{Youssin}, cf.\ \cite[(23)]{AMS}, that
\begin{equation}\label{cobid}
 [(\mathcal K,S)]
 =
 \bigl[({}^p\mathcal H^0(\mathcal K),\phi_0)\bigr]
 \quad\text{in }\Omega_{\R+}(X).
\end{equation}

Since $X$ is complete, the constant map
$a_X\colon X\to\mathrm{pt}$ is proper and induces a pushforward
homomorphism 
\[
 (a_X)_*\colon\Omega_{\R+}(X)\longrightarrow
 \Omega_{\R+}(\mathrm{pt}).
\]
On a point, perverse and ordinary cohomology coincide.
By \cite[Theorem~7.4]{Youssin}, taking degree-zero cohomology
induces an isomorphism
\[
 \Omega_{\R+}(\mathrm{pt})\overset{\sim}{\longrightarrow}W(\R),
\]
where $W(\R)$ denotes the Witt group of nondegenerate symmetric
bilinear forms over $\R$.

More explicitly, for a symmetric self-duality
$\alpha\colon\mathcal F\xrightarrow{\sim}\mathbb D_X\mathcal F$,
the class $(a_X)_*[(\mathcal F,\alpha)]$ corresponds under
this isomorphism to the Witt class of the symmetric bilinear
form on $\mathbb H^0(X,\mathcal F)$ associated with the
isomorphism
\[
 \mathbb H^0(X,\mathcal F)
 \xrightarrow{\mathbb H^0(X,\alpha)}
 \mathbb H^0(X,\mathbb D_X\mathcal F)
\overset{\sim}{\longrightarrow}
 \mathbb H^0(X,\mathcal F)^\vee,
\]
where the last isomorphism follows from Verdier duality and
the compactness of $X$.

Applying $(a_X)_*$ to the equality \eqref{cobid} of cobordism classes,
we conclude that the symmetric bilinear forms induced by $S$
and $\phi_0$ on
\[
 \mathbb H^0(X,\mathcal K)
 \quad\text{and}\quad
 \mathbb H^0(X,{}^p\mathcal H^0(\mathcal K)),
\]
respectively, represent the same class in $W(\R)$ and hence
have the same signature.
The first form is the middle intersection pairing on
$\mathbb H^0(X,\mathcal K)=H^n(\widehat X;\R)$.
Denoting the second form by $B_{\phi_0}$, we obtain
\[
 \sgn(\widehat X)
 =\sgn\bigl(\mathbb H^0(X,{}^p\mathcal H^0(\mathcal K)),
             B_{\phi_0}\bigr).
\]

For $b=0$, the summand of ${}^p\mathcal H^0(\mathcal K)$
supported on $V(\sigma)$ is
$\mathrm{IC}_{V(\sigma)}\otimes_{\R}K_\sigma^{d_\sigma}$.
Since $\dim V(\sigma)=n-d_\sigma$, we have
\[
 \mathbb H^0\bigl(V(\sigma),\mathrm{IC}_{V(\sigma)}\bigr)
 =\IH^{n-d_\sigma}(V(\sigma);\R).
\]
Let $B_{V(\sigma)}$ denote the middle intersection pairing on this
space. Consider the summand
\[
 K_\sigma^{d_\sigma}\otimes_\R
 \IH^{n-d_\sigma}(V(\sigma);\R)
\]
of $\mathbb H^0(X,{}^p\mathcal H^0(\mathcal K))$, and recall that
for $u,v\in K_\sigma^{d_\sigma}$ we have
\[
 \mathbb D_X(i_v)\circ\phi_0\circ i_u
 =B_\sigma(u,v)\,\epsilon_\sigma.
\]
We apply degree-zero hypercohomology to the above identity.
For $x\in\IH^{n-d_\sigma}(V(\sigma);\R)$, the first two
morphisms on the left-hand side induce the maps
\[
 x\longmapsto u\otimes x
 \longmapsto B_{\phi_0}(u\otimes x,-),
\]
where the latter is a linear functional on
$\mathbb H^0(X,{}^p\mathcal H^0(\mathcal K))$.
By functoriality of Verdier duality, $\mathbb D_X(i_v)$
induces the dual of the map
\[
 \IH^{n-d_\sigma}(V(\sigma);\R)
 \longrightarrow\mathbb H^0(X,{}^p\mathcal H^0(\mathcal K)),
 \quad y\longmapsto v\otimes y.
\]
Thus it sends a linear functional $\lambda$ to the functional
$y\mapsto\lambda(v\otimes y)$. In particular, the composition
on the left-hand side sends $x$ to the functional
\[
 y\longmapsto B_{\phi_0}(u\otimes x,v\otimes y).
\]
On the other hand, since $\epsilon_\sigma$ induces the middle
intersection pairing $B_{V(\sigma)}$, the right-hand side
sends $x$ to the functional
\[
 y\longmapsto B_\sigma(u,v)\,B_{V(\sigma)}(x,y).
\]
Comparing the two functionals, we obtain
\[
 B_{\phi_0}(u\otimes x,v\otimes y)
 =B_\sigma(u,v)\,B_{V(\sigma)}(x,y).
\]
Similarly, the vanishing of
$\mathbb D_X(i_v)\circ\phi_0\circ i_u$ for
$u\in K_\sigma^{d_\sigma}$ and $v\in K_\tau^{d_\tau}$ with
$\sigma\ne\tau$ implies that distinct summands are orthogonal.
We denote this orthogonal direct sum by $\bigoplus^\perp$.
Since $K_\sigma$ is concentrated in even degrees,
$K_\sigma^{d_\sigma}=0$ when $d_\sigma$ is odd.
We therefore obtain the orthogonal decomposition
\begin{equation}\label{eq6}
 \bigl(\mathbb H^0(X,{}^p\mathcal H^0(\mathcal K)),B_{\phi_0}\bigr)
 \simeq
 \bigoplus_{\substack{\sigma\in\Sigma\\ d_\sigma\ {\rm even}}}^{\perp}
 (K_\sigma^{d_\sigma},B_\sigma)\otimes_{\R}
 \bigl(\IH^{n-d_\sigma}(V(\sigma);\R),B_{V(\sigma)}\bigr).
\end{equation}

In order to compute the signature of each of the tensor products
in \eqref{eq6}, we first verify that both factors are symmetric
bilinear forms. The following observation will also be useful in
the proof of the local Hodge index formula, where we allow the
ambient dimension $n$ to be arbitrary.

\begin{lemma}[Symmetry of the local intersection pairing]\label{lem3}
For any cone $\sigma\in\Sigma$ and any $u,v\in K_\sigma^{d_\sigma}$,
we have
\[
 B_\sigma(v,u)=(-1)^{d_\sigma}B_\sigma(u,v).
\]
In particular, $B_\sigma$ is symmetric on $K_\sigma^{d_\sigma}$
whenever $d_\sigma$ is even, independently of the parity of $n$.
\end{lemma}

\begin{proof}
Let $e=\dim_\C V(\sigma)=n-d_\sigma$. The middle intersection
pairing $B_{V(\sigma)}$ on $\IH^e(V(\sigma);\R)$ introduced
above is induced by the standard self-duality $\epsilon_\sigma$
of $\mathrm{IC}_{V(\sigma)}$. To compute the symmetry sign of
$\epsilon_\sigma$, we first consider the corresponding perfect
pairing on $V(\sigma)$
\[
 \mathrm{IC}_{V(\sigma)}\otimes_\R\mathrm{IC}_{V(\sigma)}
 \longrightarrow\D_{V(\sigma)}.
\]
Since we  work with the underlying real constructible
complexes, we suppress Tate twists, which have no effect on
the symmetry signs. 
Since $O_\sigma$ is smooth of complex dimension $e$, we have
\[
 \mathrm{IC}_{V(\sigma)}|_{O_\sigma}=\R_{O_\sigma}[e],
 \quad
 \D_{V(\sigma)}|_{O_\sigma}\simeq\D_{O_\sigma}
 \simeq\R_{O_\sigma}[2e],
\]
where the last isomorphism is induced by the complex orientation.
By the normalization of $\epsilon_\sigma$, the restriction of
the above pairing to the dense orbit $O_\sigma$ is multiplication
\[
 \R_{O_\sigma}[e]\otimes_\R\R_{O_\sigma}[e]
 \longrightarrow\R_{O_\sigma}[2e],
 \quad a\otimes b\longmapsto ab.
\]
Since both factors are concentrated in cohomological degree $-e$,
interchanging them introduces the sign $(-1)^{e^2}=(-1)^e$,
cf.\ \cite[Remark~3.8(i)]{AMS}.
The intersection self-duality extends uniquely from the dense
orbit, and Verdier duality commutes with the direct image under
the closed inclusion $V(\sigma)\hookrightarrow X$. Hence
\[
 \epsilon_\sigma^t=(-1)^{n-d_\sigma}\epsilon_\sigma.
\]

Similarly, the intersection self-duality of
$\mathrm{IC}_{\widehat X}$ is $(-1)^n$-symmetric. Since proper
pushforward and passage to zeroth perverse cohomology preserve
the symmetry sign of a self-duality isomorphism
\cite[Section~3.2]{AMS}, we have
\[
 \phi_0^t=(-1)^n\phi_0.
\]

For $u,v\in K_\sigma^{d_\sigma}$, recall the defining identity
\[
 \mathbb D_X(i_v)\circ\phi_0\circ i_u
 =B_\sigma(u,v)\,\epsilon_\sigma.
\]
Taking transposes on both sides, we obtain
\[
 \begin{aligned}
 B_\sigma(u,v)\,\epsilon_\sigma^t
 &=\bigl(\mathbb D_X(i_v)\circ\phi_0\circ i_u\bigr)^t\\
 &=\mathbb D_X(i_u)\circ\mathbb D_X(\phi_0)
   \circ\mathbb D_X^2(i_v)\circ
   \mathrm{can}_{\mathrm{IC}_{V(\sigma)}}.
 \end{aligned}
\]
Since $i_v\colon\mathrm{IC}_{V(\sigma)}\to
{}^p\mathcal H^0(\mathcal K)$, the naturality of the biduality
isomorphism implies that
\[
 \mathbb D_X^2(i_v)\circ\mathrm{can}_{\mathrm{IC}_{V(\sigma)}}
 =\mathrm{can}_{{}^p\mathcal H^0(\mathcal K)}\circ i_v.
\]
Substituting into the above equality and using the definition
of $\phi_0^t$, we obtain
\[
 \begin{aligned}
 B_\sigma(u,v)\,\epsilon_\sigma^t
 &=\mathbb D_X(i_u)\circ\mathbb D_X(\phi_0)
   \circ\mathrm{can}_{{}^p\mathcal H^0(\mathcal K)}\circ i_v\\
 &=\mathbb D_X(i_u)\circ\phi_0^t\circ i_v\\
 &=(-1)^n\mathbb D_X(i_u)\circ\phi_0\circ i_v\\
 &=(-1)^n B_\sigma(v,u)\,\epsilon_\sigma.
 \end{aligned}
\]
Substituting $\epsilon_\sigma^t=(-1)^{n-d_\sigma}\epsilon_\sigma$
and canceling the isomorphism $\epsilon_\sigma$, we conclude that
\[
 B_\sigma(v,u)=(-1)^{d_\sigma}B_\sigma(u,v),
\]
as claimed.
\end{proof}

Returning to \eqref{eq6}, since both $n$ and $d_\sigma$ are even,
the orbit closure $V(\sigma)$ has even complex dimension
$n-d_\sigma$. Its middle intersection pairing $B_{V(\sigma)}$
is therefore symmetric as well.


\subsubsection{The signature on a multiplicity space}
We now compute the signature of the first factor in \eqref{eq6}.
For this calculation the ambient dimension $n$ may be arbitrary.

\begin{proposition}[Local Hodge index formula]\label{prop7}
Let $\sigma\in\Sigma$, with $d=d_\sigma=\dim\sigma$. Then
\[
 \sgn(K_\sigma^d,B_\sigma)
   =\lambda_{f,\sigma}(-1)
   =\sum_{j\ge0}(-1)^j s_{\sigma,2j-d}.
\]
For odd $d$ all three expressions vanish.
\end{proposition}

The proof rests on the K\"ahler package for the graded multiplicity
space $K_\sigma$. We first prove Hard Lefschetz on $K_\sigma$
and deduce the primitive decomposition. For even $d$, this decomposition
expresses $\lambda_{f,\sigma}(-1)$ as an alternating sum of the
dimensions of the primitive subspaces. The Hodge--Riemann bilinear
relations then show that the same alternating sum computes the
signature of $B_\sigma$ on $K_\sigma^d$.

For $\sigma\in\Sigma$ with $d=\dim\sigma$, let 
$e=\dim V(\sigma)=n-d$. The cohomology of the fiber over $x_\sigma$ already tells us the Hodge
type of $K_\sigma^{2j}$. But, as simple examples show, even for a smooth fiber, its Lefschetz
isomorphisms do not necessarily restrict to the multiplicity spaces.

Let us choose an $f$-ample line bundle on $\widehat X$ and let $\eta$ be
its first Chern class. Cup product with $\eta$ induces maps on the
underlying real perverse sheaves
\[
 L_b\colon{}^p\mathcal H^b(\mathcal K)
       \longrightarrow{}^p\mathcal H^{b+2}(\mathcal K).
\]
Recall that $u\mapsto i_u$ identifies $K_\sigma^{d+b}$ with
$\operatorname{Hom}(\mathrm{IC}_{V(\sigma)},{}^p\mathcal H^b(\mathcal K))$.
Thus $L_b\circ i_u$ corresponds to a unique vector in
$K_\sigma^{d+b+2}$. This defines $L$ by
\[
 L\colon K_\sigma^{d+b}\longrightarrow K_\sigma^{d+b+2},
 \quad i_{Lu}=L_b\circ i_u .
\]

\begin{lemma}[Hodge type and relative Hard Lefschetz]\label{lem4}
The multiplicity space $K_\sigma^{2j}$ has Hodge type $(j,j)$.
For every integer $r\ge0$, the map
\[
 L^r\colon K_\sigma^{d-r}\longrightarrow K_\sigma^{d+r}
\]
is an isomorphism. Moreover, $L$ is self-adjoint with respect to
$B_\sigma$, that is, for any $u\in K_\sigma^{d+b}$ and
$v\in K_\sigma^{d-b-2}$, we have
\[
 B_\sigma(Lu,v)=B_\sigma(u,Lv).
\]
\end{lemma}

\begin{proof}
To identify the Hodge structure on $K_\sigma^{2j}$, we revisit
the stalk calculation following \eqref{eq2}. Since the
isomorphism in \eqref{eq2} is noncanonical, the realization
of $K_\sigma^{2j}$ as a subspace of $H^{2j}(f^{-1}(x_\sigma);\R)$
may depend on the choice of a decomposition isomorphism. We make
this choice in the derived category of mixed Hodge modules,
so that the resulting inclusion respects the Hodge structures.

Recall that $\eta$ is the first Chern class of the $f$-ample
line bundle on $\widehat X$ chosen above. By relative Hard
Lefschetz for $\eta$ \cite[Theorem~5.3.1 and Remark~5.3.12]{Saito} and
Deligne's criterion \cite[Theorem~1.5 and Remark~1.10]{Deligne},
we may choose a decomposition isomorphism
\[
 Rf_*\mathrm{IC}^H_{\widehat X}\simeq
 \bigoplus_{b\in\Z}
 \mathcal H^b(Rf_*\mathrm{IC}^H_{\widehat X})[-b]
\]
in the derived category of mixed Hodge modules on $X_\Sigma$, where
$\mathrm{IC}^H_{\widehat X}$ denotes the intersection Hodge
module on $\widehat X$.
For $b=2j-d$, the summand of
$\mathcal H^b(Rf_*\mathrm{IC}^H_{\widehat X})$ with strict
support $V(\sigma)$ has underlying perverse sheaf
$\mathrm{IC}_{V(\sigma)}\otimes_\R K_\sigma^{2j}$.
Since $\mathrm{IC}_{V(\sigma)}|_{O_\sigma}=\R_{O_\sigma}[n-d]$,
the fiber of the corresponding variation of Hodge structure
at $x_\sigma$ is $K_\sigma^{2j}$.
The stalk cohomology of this summand at $x_\sigma$ is
concentrated in degree $d-n$. After the shift $[-b]$, this
degree becomes $d-n+b=2j-n$. Taking stalk cohomology in
this degree and applying proper base change, our choice of
decomposition identifies $K_\sigma^{2j}$ with a Hodge
substructure of $H^{2j}(f^{-1}(x_\sigma);\R)$.
By \cite[Theorem~4.1]{dCMM}, the mixed Hodge structure on
the latter is pure of weight $2j$ and of Hodge--Tate type.
Hence $K_\sigma^{2j}$ is also pure of type $(j,j)$, i.e.,
\[
 K_\sigma^{2j}\simeq\R(-j)^{\oplus s_{\sigma,2j-d}}.
\]

We next apply the relative Hard Lefschetz theorem, e.g., see 
\cite[Theorem~2.3.3]{dCM}. For every $r\ge0$, cup product with
$\eta^r$ induces an isomorphism
\[
 L^r\colon{}^p\mathcal H^{-r}(\mathcal K)
      \overset{\sim}{\longrightarrow} {}^p\mathcal H^r(\mathcal K).
\]
Applying the functor $\operatorname{Hom}(\mathrm{IC}_{V(\sigma)},-)$
to this isomorphism, we obtain
\[
 \operatorname{Hom}\bigl(\mathrm{IC}_{V(\sigma)},
                  {}^p\mathcal H^{-r}(\mathcal K)\bigr)
\overset{\sim}{\longrightarrow}
 \operatorname{Hom}\bigl(\mathrm{IC}_{V(\sigma)},
                  {}^p\mathcal H^r(\mathcal K)\bigr),
 \quad i_u\longmapsto L^r\circ i_u.
\]
Since $L^r\circ i_u=i_{L^ru}$, this is exactly the map
\[
 L^r\colon K_\sigma^{d-r}\overset{\sim}{\longrightarrow}K_\sigma^{d+r}.
\]

It remains to prove that $L$ is self-adjoint. We first check
that cup product with $\eta$ is compatible with the standard
self-duality of $\mathrm{IC}_{\widehat X}$. Since $\widehat X$
is smooth, $\mathrm{IC}_{\widehat X}=\R_{\widehat X}[n]$.
Let
\[
 c_\eta\colon\R_{\widehat X}[n]\longrightarrow\R_{\widehat X}[n+2]
\]
denote cup product with $\eta$. We claim that
\begin{equation}\label{ide1}
 \epsilon_{\widehat X}[2]\circ c_\eta
 =\mathbb D_{\widehat X}(c_\eta[-2])\circ\epsilon_{\widehat X}.
\end{equation}
To see this, consider the two compositions
\[
 \begin{aligned}
 \R_{\widehat X}[n]
 &\xrightarrow{c_\eta}\R_{\widehat X}[n+2]
 \xrightarrow{\epsilon_{\widehat X}[2]}
 \bigl(\mathbb D_{\widehat X}(\R_{\widehat X}[n])\bigr)[2] \simeq\mathbb D_{\widehat X}(\R_{\widehat X}[n-2]),\\
 \R_{\widehat X}[n]
 &\xrightarrow{\epsilon_{\widehat X}}
 \mathbb D_{\widehat X}(\R_{\widehat X}[n])
 \xrightarrow{\mathbb D_{\widehat X}(c_\eta[-2])}
 \mathbb D_{\widehat X}(\R_{\widehat X}[n-2]),
 \end{aligned}
\]
so they are both elements of $ \operatorname{Hom}(\R_{\widehat X}[n], \mathbb D_{\widehat X}(\R_{\widehat X}[n-2]))$.
We will compare these morphisms as linear functionals on
$H^{2n-2}(\widehat X;\R)$. Indeed, let us recall that for any complex $C$
of sheaves on $\widehat X$, we have in the derived category
\[
 \begin{aligned}
 \operatorname{Hom}(\R_{\widehat X}[n],C)
 &\simeq\operatorname{Hom}(\R_{\widehat X},C[-n])\simeq\mathbb H^0(\widehat X,C[-n])
 =\mathbb H^{-n}(\widehat X,C),
 \end{aligned}
\]
and this isomorphism associates to a morphism
$h\colon\R_{\widehat X}[n]\to C$ the image of
$1\in H^0(\widehat X;\R)$ under $\mathbb H^{-n}(\widehat X,h)$.
For the common target of these two morphisms, Verdier duality
and compactness of $\widehat X$ imply
\[
 \begin{aligned}
 \mathbb H^{-n}\bigl(\widehat X,
       \mathbb D_{\widehat X}(\R_{\widehat X}[n-2])\bigr)
 &\simeq\mathbb H_c^n(\widehat X,\R_{\widehat X}[n-2])^\vee =H_c^{2n-2}(\widehat X;\R)^\vee=H^{2n-2}(\widehat X;\R)^\vee.
 \end{aligned}
\]

Let $\langle-,-\rangle_{\widehat X}$ denote the Poincar\'e duality
pairing between cohomology classes of complementary degrees on
$\widehat X$, and let $\mathrm{PD}$ be the corresponding
isomorphism $a\mapsto\langle a,-\rangle_{\widehat X}$. 
The map induced by $\epsilon_{\widehat X}[2]\circ c_\eta$
on hypercohomology in degree $-n$ is
\[
 \begin{array}{ccccc}
 H^0(\widehat X;\R)
 &\xrightarrow{\eta\cup-}& H^2(\widehat X;\R)
 &\xrightarrow{\mathrm{PD}}& H^{2n-2}(\widehat X;\R)^\vee\\
 1&\longmapsto&\eta&\longmapsto&
 \langle\eta,-\rangle_{\widehat X}.
 \end{array}
\]
On the other hand, the map induced by
$\mathbb D_{\widehat X}(c_\eta[-2])\circ\epsilon_{\widehat X}$
on hypercohomology in degree $-n$ is
\[
 \begin{array}{ccccc}
 H^0(\widehat X;\R)
 &\xrightarrow{\mathrm{PD}}& H^{2n}(\widehat X;\R)^\vee
 &\xrightarrow{(\eta\cup-)^\vee}& H^{2n-2}(\widehat X;\R)^\vee\\
 1&\longmapsto&\langle 1,-\rangle_{\widehat X}
 &\longmapsto&\langle 1,\eta\cup-\rangle_{\widehat X}.
 \end{array}
\]
Here the second arrow is, by functoriality of Verdier duality,
the dual of
\[
 \mathbb H^n(\widehat X,c_\eta[-2])\colon
 H^{2n-2}(\widehat X;\R)\longrightarrow H^{2n}(\widehat X;\R),
 \quad z\longmapsto\eta\cup z.
\]
Since
\[
 \langle 1,\eta\cup z\rangle_{\widehat X}
 =\langle\eta,z\rangle_{\widehat X}
\]
for every $z\in H^{2n-2}(\widehat X;\R)$, the two functionals
coincide. This proves our claim in \eqref{ide1}.

We now pass to the direct image under $f$. Since $f$ is proper,
Verdier duality commutes with $Rf_*$, and the self-duality
$\epsilon_{\widehat X}$ induces the self-duality
$S\colon\mathcal K\xrightarrow{\sim}\mathbb D_X\mathcal K$.
Applying $Rf_*$ to the identity \eqref{ide1}, we obtain
\begin{equation}\label{ide2}
 S[2]\circ Rf_*c_\eta
 =\mathbb D_X\bigl(Rf_*(c_\eta[-2])\bigr)\circ S.
\end{equation}
We now take perverse cohomology in degree $b$. Recall that
$L_b$ is the map induced by cup product with $\eta$,
\[
 L_b={}^p\mathcal H^b(Rf_*c_\eta)\colon
 {}^p\mathcal H^b(\mathcal K)\longrightarrow
 {}^p\mathcal H^{b+2}(\mathcal K),
\]
and that $\phi_b$ is the isomorphism induced by the self-duality
$S$ of $\mathcal K$,
\[
 \phi_b\colon{}^p\mathcal H^b(\mathcal K)
 \xrightarrow{{}^p\mathcal H^b(S)}
 {}^p\mathcal H^b(\mathbb D_X\mathcal K)
 \overset{\sim}{\longrightarrow}
 \mathbb D_X\bigl({}^p\mathcal H^{-b}(\mathcal K)\bigr).
\]
Since ${}^p\mathcal H^b(S[2])={}^p\mathcal H^{b+2}(S)$,
the left-hand side of the identity \eqref{ide2} induces the map
\[
 {}^p\mathcal H^b(S[2])\circ{}^p\mathcal H^b(Rf_*c_\eta)
 =\phi_{b+2}\circ L_b.
\]
On the right, we use the natural isomorphism
${}^p\mathcal H^b\circ\mathbb D_X
\simeq\mathbb D_X\circ{}^p\mathcal H^{-b}$ to identify
\[
 \begin{aligned}
 {}^p\mathcal H^b\bigl(\mathbb D_X(Rf_*(c_\eta[-2]))\bigr)
 &\simeq\mathbb D_X\bigl({}^p\mathcal H^{-b}(Rf_*(c_\eta[-2]))\bigr)\\
 &=\mathbb D_X\bigl({}^p\mathcal H^{-b-2}(Rf_*c_\eta)\bigr)\\
 &=\mathbb D_X(L_{-b-2}).
 \end{aligned}
\]
Since ${}^p\mathcal H^b(S)=\phi_b$ under the same identification,
we conclude that
\begin{equation}\label{ide3}
 \phi_{b+2}\circ L_b=\mathbb D_X(L_{-b-2})\circ\phi_b.
\end{equation}

Finally, let $u\in K_\sigma^{d+b}$ and $v\in K_\sigma^{d-b-2}$.
By the definition of $L$ on the multiplicity spaces,
\[
 i_{Lu}=L_b\circ i_u,\quad i_{Lv}=L_{-b-2}\circ i_v.
\]
Using the definition of $B_\sigma$ and the identity \eqref{ide3},
we obtain
\[
 \begin{aligned}
 B_\sigma(Lu,v)\,\epsilon_\sigma
 &=\mathbb D_X(i_v)\circ\phi_{b+2}\circ i_{Lu}\\
 &=\mathbb D_X(i_v)\circ\phi_{b+2}\circ L_b\circ i_u\\
 &=\mathbb D_X(i_v)\circ\mathbb D_X(L_{-b-2})
                         \circ\phi_b\circ i_u\\
 &=\mathbb D_X(L_{-b-2}\circ i_v)\circ\phi_b\circ i_u\\
 &=\mathbb D_X(i_{Lv})\circ\phi_b\circ i_u\\
 &=B_\sigma(u,Lv)\,\epsilon_\sigma.
 \end{aligned}
\]
Since $\epsilon_\sigma$ is an isomorphism, it follows that
$B_\sigma(Lu,v)=B_\sigma(u,Lv)$, as desired.
\end{proof}

For $0\le 2j\le d$, the primitive subspace in degree $2j$ is defined as
\[
 P_\sigma^{2j}=
 \ker\bigl(L^{d-2j+1}\colon K_\sigma^{2j}
                   \longrightarrow K_\sigma^{2d-2j+2}\bigr).
\]
We then have the following.
\begin{lemma}[Primitive decomposition]\label{lem5}
For $0\le k\le d$, we have
\[
 K_\sigma^{2k}
 =\bigoplus_{j=0}^{\min(k,d-k)}L^{k-j}P_\sigma^{2j},
\]
with
\[
 \dim_\R L^{k-j}P_\sigma^{2j}=\dim_\R P_\sigma^{2j}
 \quad\text{for } \ 0\le j\le\min(k,d-k).
\]
If $d=2m$, then
\[
 K_\sigma^d
 =\bigoplus_{0\le j\le m}^{\perp}L^{m-j}P_\sigma^{2j}.
\]
More precisely, for $x\in P_\sigma^{2j}$ and $y\in P_\sigma^{2k}$
with $0\le j,k\le m$, we have
\[
 B_\sigma(L^{m-j}x,L^{m-k}y)
 =\begin{cases}
  0,&j\ne k,\\
  B_\sigma(x,L^{d-2j}y),&j=k.
 \end{cases}
\]
\end{lemma}

\begin{proof}
First, $K_\sigma^i=0$ for $i>2d$, since its dual is
$K_\sigma^{2d-i}=0$. Suppose $0\le 2k\le d$. We claim that
\[
 K_\sigma^{2k}=P_\sigma^{2k}\oplus L K_\sigma^{2k-2}.
\]
For $k=0$ the second summand is zero and $L^{d+1}$ has zero
target, so $P_\sigma^0=K_\sigma^0$.
For $k\ge1$, by the Hard Lefschetz isomorphism of
Lemma~\ref{lem4}, the composition
\[
 K_\sigma^{2k-2}
 \overset{L}{\longrightarrow} K_\sigma^{2k}
 \xrightarrow{L^{d-2k+1}}K_\sigma^{2d-2k+2}
\]
is an isomorphism. In particular, $L$ is injective on
$K_\sigma^{2k-2}$.
Now let $z\in K_\sigma^{2k}$, $k\ge1$. We need to find $u\in K_\sigma^{2k-2}$
such that $z-Lu$ is primitive, that is,
$L^{d-2k+1}(z-Lu)=0$, 
or equivalently,
\[
 L^{d-2k+2}u=L^{d-2k+1}z.
\]
Since $L^{d-2k+2}$ is an isomorphism on $K_\sigma^{2k-2}$, such a $u$ exists and
is unique. Hence every $z\in K_\sigma^{2k}$ admits a unique
decomposition
\[
 z=(z-Lu)+Lu,\quad
 z-Lu\in P_\sigma^{2k},\quad Lu\in LK_\sigma^{2k-2},
\]
which proves the claim.

Starting with $K_\sigma^0=P_\sigma^0$, suppose by induction that
the asserted decomposition holds in degree $2k-2$. By injectivity,
\[
 L K_\sigma^{2k-2}
 =\bigoplus_{j=0}^{k-1} L^{k-j}P_\sigma^{2j}.
\]
Adjoining $P_\sigma^{2k}$ proves the formula for $2k\le d$.
If $2k>d$, then $2(d-k)<d$, so we can apply the isomorphism
$L^{2k-d}\colon K_\sigma^{2(d-k)}\to K_\sigma^{2k}$ to the
decomposition in degree $2(d-k)$. For $0\le j\le d-k$ it takes
$L^{d-k-j}P_\sigma^{2j}$ onto $L^{k-j}P_\sigma^{2j}$ since
$(2k-d)+(d-k-j)=k-j$. All the maps used on the individual
summands are injective, so their dimensions are unchanged.

Finally, let $d=2m$. For $x$ and $y$ as in the statement,
the fact that $L$ is self-adjoint implies
\[
 B_\sigma(L^{m-j}x,L^{m-k}y)
 =B_\sigma(x,L^{d-j-k}y)=B_\sigma(L^{d-j-k}x,y).
\]
If $j<k$, then $d-j-k\ge d-2k+1$, so $L^{d-j-k}y=0$.
If $j>k$, then $d-j-k\ge d-2j+1$, so $L^{d-j-k}x=0$.
For $j=k$ the first equality is the asserted formula.
\end{proof}

To compute the signature of $B_\sigma$ on $K_\sigma^d$ for even $d$,
it remains to find the sign of its restriction to each of the
orthogonal summands in Lemma~\ref{lem5}.

\begin{lemma}[Hodge--Riemann relations on the primitive subspaces]\label{lem6}
Suppose $d=2m$. For $0\le j\le m$ and $0\ne x\in P_\sigma^{2j}$,
\[
 (-1)^j B_\sigma(x,L^{d-2j}x)>0.
\]
\end{lemma}

\begin{proof}
Let $r=d-2j$ and $e=\dim_\C V(\sigma)=n-d$. We may assume
that $P_\sigma^{2j}\ne0$. To apply the relative Hodge--Riemann
relations, we first show that $P_\sigma^{2j}$ is the multiplicity
space of $\mathrm{IC}_{V(\sigma)}$ in the primitive part
\[
 \mathcal P^{-r}:=
 \ker\bigl(L^{r+1}\colon{}^p\mathcal H^{-r}(\mathcal K)
         \longrightarrow{}^p\mathcal H^{r+2}(\mathcal K)\bigr).
\]
Since $d-r=2j$, we have the identification
\[
 K_\sigma^{2j}\simeq
 \operatorname{Hom}\bigl(\mathrm{IC}_{V(\sigma)},
                         {}^p\mathcal H^{-r}(\mathcal K)\bigr),
 \quad x\longmapsto i_x.
\]
By the definition of $L$ on the multiplicity spaces, we have
$L^{r+1}\circ i_x=i_{L^{r+1}x}$. Since the functor
$\operatorname{Hom}(\mathrm{IC}_{V(\sigma)},-)$ preserves
kernels, we therefore obtain
\[
 \begin{aligned}
 \operatorname{Hom}\bigl(\mathrm{IC}_{V(\sigma)},\mathcal P^{-r}\bigr)
 &\simeq\ker\bigl(L^{r+1}\colon K_\sigma^{d-r}
                         \longrightarrow K_\sigma^{d+r+2}\bigr)\\
 &=\ker\bigl(L^{d-2j+1}\colon K_\sigma^{2j}
                         \longrightarrow K_\sigma^{2d-2j+2}\bigr)\\
 &=P_\sigma^{2j}.
 \end{aligned}
\]

By Saito's direct image theorem \cite[Theorem~5.3.1]{Saito},
$\mathcal P^{-r}$ underlies a polarized Hodge module of weight
$n-r$. Let $\mathcal M_\sigma$ be its summand with strict
support $V(\sigma)$ \cite[(5.1.3.5), (5.1.5.3)]{Saito}.
Since the local systems in the toric decomposition theorem
are constant, the above calculation identifies the perverse
sheaf underlying $\mathcal M_\sigma$ with
\[
 \mathrm{IC}_{V(\sigma)}\otimes_\R P_\sigma^{2j}.
\]
By Saito's structure theorem for polarizable Hodge modules
\cite[Theorem~3.21]{SaitoMHM}, $\mathcal M_\sigma$
is the intermediate extension of a polarized variation of Hodge
structure of weight $n-r-e=2j$ on a dense Zariski open subset
$U$ of $O_\sigma$. Since $\mathrm{IC}_{V(\sigma)}|_U=\R_U[e]$, the
fiber of this variation at $x_\sigma\in U$ is $P_\sigma^{2j}$.
Let $Q$ denote the polarization on this fiber.

We will show that, for all $x,y\in P_\sigma^{2j}$,
\begin{equation}\label{ide5}
 Q(x,y)=(-1)^j B_\sigma(x,L^r y).
\end{equation}
Since $r=d-2j$, the lemma will then follow once we prove that
$Q$ is positive definite.

Let $\mathcal A$ be the real perverse sheaf underlying a pure
Hodge module of weight $w$ on a complex algebraic variety $Y$.
A polarization of this Hodge module in the sense of
\cite[\S5.2.10]{Saito} induces a perfect pairing
\[
 S\colon\mathcal A\otimes_\R\mathcal A
 \longrightarrow\D_Y(-w)\simeq\D_Y,
\]
where $\D_Y$ denotes the dualizing complex of $Y$.
As in \cite[Proposition~3.10 and Remark~3.11]{AMS}, the last
isomorphism amounts to forgetting the Tate twist in the
topological setting, by identifying the underlying real line
of $\R(-w)$ with $\R$ using the complex orientation.

Recall from Remark~\ref{rem3} that $S^\sharp$ denotes the
morphism associated with $S$ under the tensor--Hom adjunction. 
Since $S$ is a perfect pairing,
this morphism is a self-duality isomorphism
\[
 S^\sharp\colon\mathcal A \overset{\sim}{\longrightarrow}\mathbb D_Y\mathcal A.
\]

To compare $Q(x,y)$ with $B_\sigma(x,L^r y)$, we compute in
two ways the self-duality of
$\mathrm{IC}_{V(\sigma)}\otimes_\R P_\sigma^{2j}$
induced by the polarization of $\mathcal M_\sigma$.
We first use the polarization $Q$ of the fiber of the corresponding
variation of Hodge structure on $U$, and then the relative
Hodge--Riemann relations for $f$.

Let $\delta_a=(-1)^{a(a-1)/2}$.
By \cite[Lemma~5.2.12]{Saito}, the passage from the polarization
of a variation to that of its intersection Hodge module introduces
the sign $\delta_a$, where $a$ is the dimension of the support.
Since the local system underlying the variation on $U$ is
constant, its polarization is the same bilinear form $Q$ on
every fiber. Moreover, $\epsilon_\sigma$ extends the standard
self-duality of $\R_U[e]$. Thus the polarization of
$\mathcal M_\sigma$ induces the self-duality
\[
 \epsilon_\sigma\otimes\delta_e Q^\sharp,
\]
where
\[
 Q^\sharp\colon P_\sigma^{2j}\longrightarrow
 (P_\sigma^{2j})^\vee,\quad x\longmapsto Q(x,-).
\]

We next compute the same self-duality using the fact that
$\mathcal M_\sigma$ is a direct summand of the primitive
Hodge module in perverse degree $-r$.
By the same sign convention, the polarization of
$\mathrm{IC}^H_{\widehat X}$ induces the self-duality
$\delta_n\epsilon_{\widehat X}$
\cite[\S5.4.1]{Saito}, \cite[(28) and Remark~3.16]{AMS}.
For each $b\in\Z$, let
\[
 A_b={}^p\mathcal H^b(\mathcal K),
 \quad\text{where}\quad
 \mathcal K=Rf_*\mathrm{IC}_{\widehat X}.
\]
Since $\phi_{-r}$ is the duality isomorphism induced by
$\epsilon_{\widehat X}$ under proper pushforward and passage
to perverse cohomology in degree $-r$, the corresponding
isomorphism induced by $\delta_n\epsilon_{\widehat X}$ is
\[
 \delta_n\phi_{-r}\colon A_{-r} \overset{\sim}{\longrightarrow}\mathbb D_X A_r.
\]
Let
\[
 S_{-r}\colon A_{-r}\otimes_\R A_r\longrightarrow\D_X
\]
denote the perfect pairing corresponding to this isomorphism
under the tensor--Hom adjunction of Remark~\ref{rem3}, so that
\[
 S_{-r}^\sharp=\delta_n\phi_{-r}.
\]

By Saito's relative Hodge--Riemann relations (cf.
\cite[Theorem~5.3.1, (5.3.1.3) and Remark~5.3.12]{Saito}),
the polarization of the primitive Hodge module with underlying
perverse sheaf
\[
 \mathcal P^{-r}=\ker\bigl(L^{r+1}\colon A_{-r}\longrightarrow A_{r+2}\bigr)
\]
induces the restriction to
$\mathcal P^{-r}\otimes_\R\mathcal P^{-r}$ of the pairing
\[
 A_{-r}\otimes_\R A_{-r}
 \xrightarrow{\mathrm{id}\otimes L^r}
 A_{-r}\otimes_\R A_r
 \xrightarrow{\delta_r S_{-r}}
 \D_X.
\]

Let
\[
 \iota_\sigma\colon
 \mathrm{IC}_{V(\sigma)}\otimes_\R P_\sigma^{2j}
\lhook\joinrel\longrightarrow \mathcal P^{-r}
\lhook\joinrel\longrightarrow A_{-r}
\]
denote the inclusion of the underlying perverse sheaf of
$\mathcal M_\sigma$ into $A_{-r}$.
Since $\mathcal M_\sigma$ is the summand with strict support
$V(\sigma)$ of the primitive Hodge module, its polarization
is the restriction of the primitive polarization to this
summand. Thus the pairing induced by the polarization of
$\mathcal M_\sigma$ is the composition
\begin{equation}\label{ide6a}
 \begin{aligned}
 &\bigl(\mathrm{IC}_{V(\sigma)}\otimes_\R P_\sigma^{2j}\bigr)
 \otimes_\R
 \bigl(\mathrm{IC}_{V(\sigma)}\otimes_\R P_\sigma^{2j}\bigr)\xrightarrow{\iota_\sigma\otimes\iota_\sigma}
 A_{-r}\otimes_\R A_{-r}
 \xrightarrow{\mathrm{id}\otimes L^r}
 A_{-r}\otimes_\R A_r
 \xrightarrow{\delta_r S_{-r}}
 \D_X.
 \end{aligned}
\end{equation}
Since
\[
 (\mathrm{id}\otimes L^r)\circ
 (\iota_\sigma\otimes\iota_\sigma)
 =\iota_\sigma\otimes(L^r\circ\iota_\sigma),
\]
we compute the self-duality associated with the pairing
\eqref{ide6a} by applying \eqref{ide6b} with
$\beta=\delta_r S_{-r}$, $u=\iota_\sigma$ and
$v=L^r\circ\iota_\sigma$. We obtain
\[
 \begin{aligned}
 &\bigl(\delta_r S_{-r}\circ
   (\iota_\sigma\otimes(L^r\circ\iota_\sigma))\bigr)^\sharp\\
 &\quad=\delta_r\,\mathbb D_X(L^r\circ\iota_\sigma)
         \circ S_{-r}^\sharp\circ\iota_\sigma\\
 &\quad=\delta_r\,\mathbb D_X(\iota_\sigma)
         \circ\mathbb D_X(L^r)
         \circ S_{-r}^\sharp\circ\iota_\sigma\\
 &\quad=\delta_n\delta_r\,\mathbb D_X(\iota_\sigma)
         \circ\mathbb D_X(L^r)
         \circ\phi_{-r}\circ\iota_\sigma,
 \end{aligned}
\]
where the second equality follows from the contravariance of
Verdier duality and the last from
$S_{-r}^\sharp=\delta_n\phi_{-r}$.

On the other hand, we have already seen that the self-duality
induced by the polarization of $\mathcal M_\sigma$ is
$\epsilon_\sigma\otimes\delta_e Q^\sharp$. Comparing the two
expressions for this self-duality, we obtain
\begin{equation}\label{ide7}
 \epsilon_\sigma\otimes\delta_e Q^\sharp
 =\delta_n\delta_r\,
 \mathbb D_X(\iota_\sigma)\circ\mathbb D_X(L^r)
 \circ\phi_{-r}\circ\iota_\sigma.
\end{equation}

To recover the bilinear form $Q$ on the multiplicity space
$P_\sigma^{2j}$ from \eqref{ide7}, for each $z\in P_\sigma^{2j}$
let
\[
 j_z\colon\mathrm{IC}_{V(\sigma)}
 \longrightarrow
 \mathrm{IC}_{V(\sigma)}\otimes_\R P_\sigma^{2j},
 \quad a\longmapsto a\otimes z.
\]
By the definition of $i_z$, we have
$i_z=\iota_\sigma\circ j_z$.
For $x,y\in P_\sigma^{2j}$, we precompose both sides of
\eqref{ide7} with $j_x$ and postcompose them with
$\mathbb D_X(j_y)$. We obtain the following equality of
morphisms from $\mathrm{IC}_{V(\sigma)}$ to
$\mathbb D_X\mathrm{IC}_{V(\sigma)}$:
\begin{equation}\label{ide8}
 \begin{aligned}
 &\mathbb D_X(j_y)\circ
   (\epsilon_\sigma\otimes\delta_e Q^\sharp)\circ j_x =\delta_n\delta_r\,
   \mathbb D_X(j_y)\circ\mathbb D_X(\iota_\sigma)
   \circ\mathbb D_X(L^r)\circ\phi_{-r}
   \circ\iota_\sigma\circ j_x.
 \end{aligned}
\end{equation}

On the left-hand side of \eqref{ide8}, $j_x$ acts on the
multiplicity factor by sending $1$ to $x$, whereas
$\mathbb D_X(j_y)$ acts on the dual multiplicity space by
evaluation at $y$. Thus the composition on the multiplicity
factor is
\[
 \R\xrightarrow{1\mapsto x}P_\sigma^{2j}
 \xrightarrow{\delta_e Q^\sharp}(P_\sigma^{2j})^\vee
 \xrightarrow{\lambda\mapsto\lambda(y)}\R.
\]
Since $Q^\sharp(x)(y)=Q(x,y)$, we have
\[
 \mathbb D_X(j_y)\circ
 (\epsilon_\sigma\otimes\delta_e Q^\sharp)\circ j_x
 =\delta_e Q(x,y)\,\epsilon_\sigma.
\]
On the right-hand side of \eqref{ide8}, we use
$\iota_\sigma\circ j_x=i_x$ and the contravariance of
Verdier duality to simplify the composition
\[
 \begin{aligned}
 \mathbb D_X(j_y)\circ\mathbb D_X(\iota_\sigma)
      \circ\mathbb D_X(L^r)
 &=\mathbb D_X(L^r\circ\iota_\sigma\circ j_y)=\mathbb D_X(L^r\circ i_y)=\mathbb D_X(i_{L^ry}),
 \end{aligned}
\]
where the last equality follows from the definition of the
Lefschetz action on the multiplicity spaces. Furthermore,
since $x\in K_\sigma^{d-r}$ and $L^ry\in K_\sigma^{d+r}$,
the definition of $B_\sigma$ in perverse degree $-r$ yields
\[
 \mathbb D_X(i_{L^ry})\circ\phi_{-r}\circ i_x
 =B_\sigma(x,L^ry)\,\epsilon_\sigma.
\]

Comparing the two sides of \eqref{ide8}, we obtain
\[
 \delta_e Q(x,y)\,\epsilon_\sigma
 =\delta_n\delta_r\,
 B_\sigma(x,L^ry)\,\epsilon_\sigma.
\]
As $\epsilon_\sigma$ is an isomorphism, we conclude that
\[
 Q(x,y)=\frac{\delta_n\delta_r}{\delta_e}B_\sigma(x,L^ry).
\]
Since $\delta_0=1$ and $\delta_{a+2}=-\delta_a$, we have
$\delta_n=\delta_{e+2m}=(-1)^m\delta_e$ and
$\delta_r=\delta_{2(m-j)}=(-1)^{m-j}$. Hence
\[
 \frac{\delta_n\delta_r}{\delta_e}
 =(-1)^m(-1)^{m-j}=(-1)^j.
\]
This proves the asserted identity \eqref{ide5}.

It remains to prove that $Q$ is positive definite.
By Lemma~\ref{lem4}, the multiplicity space $K_\sigma^{2j}$
has pure Hodge type $(j,j)$. Since cup product with $\eta$
is of Hodge type $(1,1)$, the map
\[
 L^{r+1}\colon K_\sigma^{2j}\longrightarrow
 K_\sigma^{2j+2r+2}(r+1)
\]
is a morphism of Hodge structures. Hence its kernel
$P_\sigma^{2j}$ is a Hodge substructure of $K_\sigma^{2j}$
and is therefore also of pure type $(j,j)$.
By the construction of $\mathcal M_\sigma$, this is the
Hodge structure on the fiber of the variation over $U$
polarized by $Q$.
Since the Weil operator $C$ acts on the $(p,q)$-component
of the Hodge decomposition by multiplication by $i^{p-q}$,
it follows that $C$ acts on $P_\sigma^{2j}$ by $i^{j-j}=1$,
that is, $Cx=x$ for every $x\in P_\sigma^{2j}$.
Since $Q$ is a polarization, we conclude that for every
nonzero $x\in P_\sigma^{2j}$,
\[
 0<Q(x,Cx)=Q(x,x)=(-1)^j B_\sigma(x,L^{d-2j}x).
 \qedhere
\]
\end{proof}

The local Hodge index formula now follows from
Lemmas~\ref{lem5} and~\ref{lem6}, as we show below.

\begin{proof}[Proof of Proposition~\ref{prop7}]
We will prove the equality
$\sgn(K_\sigma^d,B_\sigma)=\lambda_{f,\sigma}(-1)$ by expressing
both sides in terms of the dimensions of the primitive subspaces
$P_\sigma^{2j}$.

We first compute the multiplicity polynomial
\[
 \lambda_{f,\sigma}(t)=
 \sum_{k=0}^d\dim_\R K_\sigma^{2k}\,t^k
\]
using the primitive decomposition of Lemma~\ref{lem5}.
For this purpose, choose a basis of each $P_\sigma^{2j}$.
We construct a homogeneous basis of $K_\sigma$ by applying
successive powers of $L$ to these basis vectors.
In the decomposition of $K_\sigma^{2k}$ from Lemma~\ref{lem5},
the index $j$ ranges from $0$ to $\min(k,d-k)$. For fixed $j$,
the inequalities $j\le k$ and $j\le d-k$ are equivalent to
$j\le k\le d-j$. Thus the exponent $k-j$ in
$L^{k-j}P_\sigma^{2j}$ ranges from $0$ to $d-2j$.
Each basis vector $x\in P_\sigma^{2j}$ therefore contributes
to the homogeneous basis of $K_\sigma$ the vectors
\[
 x,Lx,\ldots,L^{d-2j}x
\]
in degrees $2j,2j+2,\ldots,2d-2j$, respectively.
Since a basis vector of degree $2k$ contributes $t^k$ to
$\lambda_{f,\sigma}(t)$, the contribution of the entire
Lefschetz string generated by $x$ is
\[
t^j+t^{j+1}+\cdots+t^{d-j}=t^j(1+t+\cdots+t^{d-2j}).
\]
Summing over the chosen bases of the primitive subspaces,
we obtain
\[
 \lambda_{f,\sigma}(t)=
 \sum_{0\le 2j\le d}\dim_\R P_\sigma^{2j}\,t^j
             (1+t+\cdots+t^{d-2j}).
\]

If $d$ is odd, the sum in parentheses has an even number of
terms, which cancel in pairs at $t=-1$. Hence
$\lambda_{f,\sigma}(-1)=0$. On the other hand, since
$K_\sigma$ is concentrated in even degrees, we have
$K_\sigma^d=0$, so the signature of $B_\sigma$ on $K_\sigma^d$
is also zero.

Suppose now that $d=2m$. Since $d-2j$ is even, the sum in
parentheses is $1$ at $t=-1$, so
\[
 \lambda_{f,\sigma}(-1)=
 \sum_{j=0}^m(-1)^j\dim_\R P_\sigma^{2j}.
\]

We next compute the signature of $B_\sigma$ on $K_\sigma^d$
using the Hodge--Riemann relations of Lemma~\ref{lem6}.
Each Lefschetz string generated by a basis vector
$x\in P_\sigma^{2j}$ contains exactly one vector of degree
$d=2m$, namely $L^{m-j}x$. By Lemma~\ref{lem5}, we have
the orthogonal decomposition
\[
 K_\sigma^d=\bigoplus_{j=0}^m L^{m-j}P_\sigma^{2j}.
\]
For $0\ne x\in P_\sigma^{2j}$, Lemmas~\ref{lem5} and~\ref{lem6}
imply
\[
 (-1)^j B_\sigma(L^{m-j}x,L^{m-j}x)
   =(-1)^j B_\sigma(x,L^{d-2j}x)>0.
\]
Thus the restriction of $B_\sigma$ to $L^{m-j}P_\sigma^{2j}$
is positive definite for even $j$ and negative definite for
odd $j$. Since $\dim_\R L^{m-j}P_\sigma^{2j}=\dim_\R P_\sigma^{2j}$
by Lemma~\ref{lem5}, we conclude that
\[
 \sgn(K_\sigma^d,B_\sigma)
   =\sum_{j=0}^m(-1)^j\dim_\R P_\sigma^{2j}
   =\lambda_{f,\sigma}(-1).
\]
The last equality in the statement follows from \eqref{eq4}.
\end{proof}

\begin{remark}\label{rem2}
For each nonzero cone $\sigma\in\Sigma$, the multiplicity
polynomial $\lambda_{f,\sigma}(t)$ of \eqref{eq4} is the local
$h$-polynomial of the subdivision of $\sigma$ induced by
$\widehat\Sigma$, in the sense of Stanley \cite{StanleyLocal}
and Katz--Stapledon \cite{KS}
(see \cite[Lemma~6.4]{KS} and
\cite[Remarks~5.7 and~7.7]{dCMM}).
Thus Proposition~\ref{prop7} identifies the value at $-1$ of
this local $h$-polynomial with the signature of the pairing
$B_\sigma$ on $K_\sigma^{d_\sigma}$.
\end{remark}


\subsubsection{The signature of the resolution}
Suppose $n$ is even. Let $B$ and $B'$ be two nondegenerate real
symmetric bilinear forms with signatures
\[
 \sgn(B)=p-q,\quad \sgn(B')=u-v,
\]
where $p$ and $u$ are the positive indices of $B$ and $B'$,
respectively, and $q$ and $v$ their negative indices.
Choose bases in which the matrices of $B$ and $B'$ are diagonal
with entries $\pm1$. Since
\[
 (B\otimes B')(x\otimes y,x\otimes y)=B(x,x)\,B'(y,y),
\]
the diagonal matrix of $B\otimes B'$ in the corresponding tensor
product basis has $pu+qv$ entries equal to $+1$ and $pv+qu$
entries equal to $-1$. Hence
\[
 \sgn(B\otimes B')=(pu+qv)-(pv+qu)
 =(p-q)(u-v)=\sgn(B)\,\sgn(B').
\]

Applying this identity to each summand in \eqref{eq6} and using
Proposition~\ref{prop7}, we obtain
\[
 \begin{aligned}
 \sgn(\widehat X)
 &=\sum_{\substack{\sigma\in\Sigma\\ d_\sigma\ {\rm even}}}
   \sgn(K_\sigma^{d_\sigma},B_\sigma)\,\sgn(V(\sigma))\\
 &=\sum_{\sigma\in\Sigma}
   \lambda_{f,\sigma}(-1)\,\sgn(V(\sigma)),
 \end{aligned}
\]
where in the second equality we used the fact that
$\lambda_{f,\sigma}(-1)=0$ for odd $d_\sigma$.
Since $\lambda_{f,0}(t)=1$ and $V(0)=X$, separating the term
corresponding to the zero cone, we conclude that
\begin{equation}\label{eq7}
 \sgn(\widehat X)=\sgn(X)+
 \sum_{0\ne\sigma\in\Sigma}\lambda_{f,\sigma}(-1)\,\sgn(V(\sigma)).
\end{equation}

For odd $n$, both $\sgn(\widehat X)$ and $\sgn(X)$ are zero by
convention. Each summand on the right also vanishes. Indeed, if
$d_\sigma$ is odd, then $\lambda_{f,\sigma}(-1)=0$, whereas if
$d_\sigma$ is even, then $V(\sigma)$ has odd dimension $n-d_\sigma$,
so $\sgn(V(\sigma))=0$.

\begin{proof}[Proof of Theorem~\ref{thm1}]
We argue by induction on $n$. In dimension zero $X$ is a point
and $\sgn(X)=h_\Sigma(-1)=1$. Assume \eqref{eq1} holds in all dimensions
less than $n$. On the smooth projective toric variety $\widehat X$, the projective Hodge index
formula \cite[Remark~2.12, (2.11)]{MS} yields
\[
 \sgn(\widehat X)
    =\sum_{p=0}^{n}(-1)^p\dim H^{2p}(\widehat X;\mathbb Q)
    =h_{\widehat\Sigma}(-1).
\]
Here $H^{2p}(\widehat X)$ has pure Hodge type $(p,p)$ and
the odd cohomology vanishes
\cite[Proposition~12.11 and Corollary~14.4]{Dan}.
For $\sigma\ne0$, the orbit closure $V(\sigma)=X_{\Sigma_\sigma}$ is
complete of dimension $n-d_\sigma<n$. Hence
$\sgn(V(\sigma))=h_{\Sigma_\sigma}(-1)$ by induction.
Equations~\eqref{eq7} and \eqref{eq5}
now imply
\[
 \begin{aligned}
 \sgn(X)
  &=\sgn(\widehat X)-
       \sum_{\sigma\ne0}\lambda_{f,\sigma}(-1)\,\sgn(V(\sigma))\\
  &=h_{\widehat\Sigma}(-1)-
       \sum_{\sigma\ne0}\lambda_{f,\sigma}(-1)\,h_{\Sigma_\sigma}(-1)\\
  &=h_\Sigma(-1).
 \end{aligned}
\]
\end{proof}


\subsection{Toric modifications with projective domain}\label{sec:singular}

In the proof of Theorem~\ref{thm1}, we chose a refinement
$\widehat\Sigma$ of $\Sigma$ for which the corresponding toric
variety $\widehat X$ is smooth and projective. We now show that
the smoothness assumption on $\widehat X$ can be dropped if we
use intersection cohomology in place of ordinary cohomology.

By a toric modification of $X=X_\Sigma$ we mean a proper
birational toric morphism
\[
 f\colon\widehat X=X_{\widehat\Sigma}\longrightarrow X=X_\Sigma
\]
associated with a refinement $\widehat\Sigma$ of $\Sigma$.
Since $X$ is complete, so is $\widehat X$. Thus, to ensure
that $\widehat X$ is projective, it suffices to choose it
quasi-projective, as in the toric Chow lemma \cite[Theorem 2]{Shu} or 
\cite[Proposition~2.8 and Remark~2.9]{dCMM}.

\begin{proposition}\label{prop9}
Let $f\colon\widehat X=X_{\widehat\Sigma}\to X=X_\Sigma$
be a toric modification of a complete toric variety $X$,
with $\widehat X$ projective, possibly singular.
Then the local Hodge index formula of Proposition~\ref{prop7}
holds for every $\sigma\in\Sigma$, i.e.,
\[
 \sgn(K_\sigma^{d_\sigma},B_\sigma)=\lambda_{f,\sigma}(-1).
\]
Moreover, we have
\[
 h_{\widehat\Sigma}(t)=h_\Sigma(t)+
 \sum_{0\ne\sigma\in\Sigma}
 \lambda_{f,\sigma}(t)h_{\Sigma_\sigma}(t)
\]
and
\[
 \sgn(\widehat X)=\sgn(X)+
 \sum_{0\ne\sigma\in\Sigma}
 \lambda_{f,\sigma}(-1)\,\sgn(V(\sigma)).
\]
\end{proposition}

\begin{proof}
Since $\widehat X$ is projective, the morphism $f$ is
projective as well. In fact, $f$ factors as the closed
embedding of its graph in $\widehat X\times X$ followed
by projection onto $X$.

By the toric decomposition theorem \cite[Theorem~5.1]{dCMM},
formula \eqref{eq2} holds with $\mathrm{IC}'_{\widehat X}$
in place of $\mathbb Q_{\widehat X}$, and the 
cohomological decomposition \eqref{eq3} then gets replaced by
\[
 \IH^k(\widehat X;\mathbb Q)\simeq
 \bigoplus_{\sigma\in\Sigma}\bigoplus_{j\ge0}
 \IH^{k-2j}(V(\sigma);\mathbb Q)\otimes_{\mathbb Q}
 \mathbb Q^{\oplus s_{\sigma,2j-d_\sigma}}.
\]
The identity \eqref{eq5} for the $h$-polynomials follows
as in Proposition~\ref{prop8}.

Similarly, for even $n$, the argument leading to the
orthogonal decomposition \eqref{eq6} applies without change,
with
\[
 \mathbb H^0(X,\mathcal K)=\IH^n(\widehat X;\R),
 \quad \mathcal K=Rf_*\mathrm{IC}_{\widehat X}.
\]
To deduce the signature formula \eqref{eq7}, it remains to
prove the local Hodge index formula for the multiplicity
spaces $K_\sigma^\bullet$ when $\widehat X$ is singular.

Saito's relative Hard Lefschetz theorem and Hodge--Riemann
relations \cite[Theorem~5.3.1 and Remark~5.3.12]{Saito}
apply to projective morphisms between possibly singular
varieties. Moreover, the polarization of the intersection
Hodge module $\mathrm{IC}^H_{\widehat X}$ induces the
self-duality $\delta_n\epsilon_{\widehat X}$, with the same
sign $\delta_n=(-1)^{n(n-1)/2}$ as in Lemma~\ref{lem6}, e.g., see 
\cite[Remark~3.16]{AMS}.

There are two points in the proof of Lemma~\ref{lem4}
where we used the smoothness of $\widehat X$, namely,
in the calculation of the Hodge type of $K_\sigma^{2j}$
and in the proof of the fact that $L$ is self-adjoint.

To check the Hodge type of $K_\sigma^{2j}$, choose a
projective toric resolution $p\colon Y\to\widehat X$.
Choose relatively ample line bundles for $p$ and $f$,
and let $\eta$ be the first Chern class of the latter.
As in Lemma~\ref{lem4}, we use the corresponding
decomposition isomorphisms in the derived category of
mixed Hodge modules.

Since $p$ is an isomorphism over the dense torus, the
summand with full support in perverse degree zero of
$Rp_*\mathrm{IC}^H_Y$ is $\mathrm{IC}^H_{\widehat X}$.
After applying $Rf_*$, we obtain
$Rf_*\mathrm{IC}^H_{\widehat X}$ as a direct summand of
$R(f\circ p)_*\mathrm{IC}^H_Y$. Using the decomposition
for $f$ on this summand and taking stalk cohomology in
degree $2j-n$ at $x_\sigma$, as in Lemma~\ref{lem4},
we obtain a split injection of Hodge structures
\[
 K_\sigma^{2j} \lhook\joinrel\longrightarrow
 H^{2j}((f\circ p)^{-1}(x_\sigma);\R).
\]
Since $Y$ is smooth, the group on the right is pure of
type $(j,j)$ by \cite[Theorem~4.1]{dCMM}. Hence the same
holds for $K_\sigma^{2j}$.

To show that $L$ is  self-adjoint, it suffices to verify
the compatibility \eqref{ide1} when $\widehat X$ is singular.
Recall that intersection cohomology is a graded module over
ordinary cohomology. At the level of complexes, the action of
$\eta\in H^2(\widehat X;\R)$ on $\mathrm{IC}_{\widehat X}$
is defined by tensoring the morphism
$\eta\colon\R_{\widehat X}\to\R_{\widehat X}[2]$
with $\mathrm{IC}_{\widehat X}$.
In fact, the morphism
$c_\eta\colon\mathrm{IC}_{\widehat X}\to\mathrm{IC}_{\widehat X}[2]$
can be described by either of the two horizontal compositions
in the commutative diagram
\[
\setlength{\arraycolsep}{3pt}
\begin{array}{ccccccc}
\mathrm{IC}_{\widehat X}
&\simeq&
\R_{\widehat X}\otimes_\R\mathrm{IC}_{\widehat X}
&\xrightarrow{\eta\otimes\mathrm{id}}&
\R_{\widehat X}[2]\otimes_\R\mathrm{IC}_{\widehat X}
&\simeq&\mathrm{IC}_{\widehat X}[2]\\
\Vert&&\Big\downarrow{\scriptstyle\simeq}&&
\Big\downarrow{\scriptstyle\simeq}&&\Vert\\
\mathrm{IC}_{\widehat X}
&\simeq&
\mathrm{IC}_{\widehat X}\otimes_\R\R_{\widehat X}
&\xrightarrow{\mathrm{id}\otimes\eta}&
\mathrm{IC}_{\widehat X}\otimes_\R\R_{\widehat X}[2]
&\simeq&\mathrm{IC}_{\widehat X}[2].
\end{array}
\]
Here and below, $\mathrm{id}$ denotes the identity morphism of
$\mathrm{IC}_{\widehat X}$. The vertical isomorphisms interchange
the tensor factors without introducing any signs, since
$\R_{\widehat X}$ and $\R_{\widehat X}[2]$ are concentrated
in even degrees.
Tensoring the bottom row on the right with $\mathrm{IC}_{\widehat X}$
and the top row on the left with $\mathrm{IC}_{\widehat X}$,
we see that the two morphisms
\[
\begin{aligned}
 c_\eta\otimes\mathrm{id}\colon
 \mathrm{IC}_{\widehat X}\otimes_\R\mathrm{IC}_{\widehat X}
 &\longrightarrow
 \mathrm{IC}_{\widehat X}[2]\otimes_\R\mathrm{IC}_{\widehat X},\\
 \mathrm{id}\otimes c_\eta\colon
 \mathrm{IC}_{\widehat X}\otimes_\R\mathrm{IC}_{\widehat X}
 &\longrightarrow
 \mathrm{IC}_{\widehat X}\otimes_\R\mathrm{IC}_{\widehat X}[2]
\end{aligned}
\]
coincide after identifying both targets with
$(\mathrm{IC}_{\widehat X}\otimes_\R\mathrm{IC}_{\widehat X})[2]$.
Indeed, under these identifications, both are represented by
the same morphism
\[
 \mathrm{IC}_{\widehat X}\otimes_\R\R_{\widehat X}
 \otimes_\R\mathrm{IC}_{\widehat X}
 \xrightarrow{\mathrm{id}\otimes\eta\otimes\mathrm{id}}
 \mathrm{IC}_{\widehat X}\otimes_\R\R_{\widehat X}[2]
 \otimes_\R\mathrm{IC}_{\widehat X}.
\]
Let
\[
 \beta\colon\mathrm{IC}_{\widehat X}\otimes_\R
 \mathrm{IC}_{\widehat X}\longrightarrow\D_{\widehat X}
\]
be the perfect pairing corresponding to the standard
self-duality $\epsilon_{\widehat X}$ of
$\mathrm{IC}_{\widehat X}$. Composing the two morphisms
above with $\beta[2]$, we obtain the equality of pairings
\begin{equation}\label{ide9}
 \beta[2]\circ(c_\eta\otimes\mathrm{id})
 =\beta[2]\circ(\mathrm{id}\otimes c_\eta)
 \colon\mathrm{IC}_{\widehat X}\otimes_\R
 \mathrm{IC}_{\widehat X}\longrightarrow\D_{\widehat X}[2].
\end{equation}
Under the tensor--Hom adjunction, both pairings in
\eqref{ide9} correspond to the same morphism
\[
 \mathrm{IC}_{\widehat X}\longrightarrow
 \bigl(\mathbb D_{\widehat X}\mathrm{IC}_{\widehat X}\bigr)[2].
\]
We now compute this morphism separately for each side of \eqref{ide9}.
On the left-hand side, we regard $\beta[2]$ as a pairing
\[
 \mathrm{IC}_{\widehat X}[2]\otimes_\R\mathrm{IC}_{\widehat X}
 \longrightarrow\D_{\widehat X}[2].
\]
Since $\beta^\sharp=\epsilon_{\widehat X}$, the corresponding
morphism is
\[
 \epsilon_{\widehat X}[2]\colon\mathrm{IC}_{\widehat X}[2]
 \longrightarrow
 \bigl(\mathbb D_{\widehat X}\mathrm{IC}_{\widehat X}\bigr)[2].
\]
Applying \eqref{ide6b} with $u=c_\eta$ and $v=\mathrm{id}$,
we obtain
\[
 \bigl(\beta[2]\circ(c_\eta\otimes\mathrm{id})\bigr)^\sharp
 =\epsilon_{\widehat X}[2]\circ c_\eta.
\]
On the right-hand side, we regard $\beta[2]$ as a pairing
\[
 \mathrm{IC}_{\widehat X}\otimes_\R\mathrm{IC}_{\widehat X}[2]
 \longrightarrow\D_{\widehat X}[2].
\]
Here the shifts in the second factor and in the target cancel
under the tensor--Hom adjunction, since
\[
 \bigl(\mathbb D_{\widehat X}
       (\mathrm{IC}_{\widehat X}[2])\bigr)[2]
 \simeq\mathbb D_{\widehat X}\mathrm{IC}_{\widehat X}.
\]
Thus the corresponding morphism is $\epsilon_{\widehat X}$.
Applying \eqref{ide6b} with $u=\mathrm{id}$ and $v=c_\eta$,
we obtain
\[
 \bigl(\beta[2]\circ(\mathrm{id}\otimes c_\eta)\bigr)^\sharp
 =\bigl(\mathbb D_{\widehat X}(c_\eta)\bigr)[2]
       \circ\epsilon_{\widehat X}.
\]
Comparing the two expressions we get that
\[
 \epsilon_{\widehat X}[2]\circ c_\eta
 =\bigl(\mathbb D_{\widehat X}(c_\eta)\bigr)[2]
       \circ\epsilon_{\widehat X}
 =\mathbb D_{\widehat X}(c_\eta[-2])\circ\epsilon_{\widehat X}.
\]
This proves \eqref{ide1} also in the singular case.
Applying $Rf_*$ and passing to perverse cohomology as in
Lemma~\ref{lem4}, we obtain the fact that $L$ is self-adjoint 
on the multiplicity spaces, as claimed.

The proofs of Lemmas~\ref{lem5} and~\ref{lem6} now apply
without change, and the local Hodge index formula follows
as in Proposition~\ref{prop7}. Taking signatures in
\eqref{eq6} proves \eqref{eq7} for even $n$. For odd $n$,
both sides of \eqref{eq7} vanish for the same reasons as
in the case of a resolution.
\end{proof}

Since the projective case of Theorem~\ref{thm1} holds for
singular toric varieties as well
\cite[Section~1, (1.7)--(1.8)]{MS}, we can now use
Proposition~\ref{prop9} to carry out the induction in the
proof of Theorem~\ref{thm1} with any refinement of $\Sigma$
for which the domain $\widehat X$ of $f$ is projective.


\subsection{The signature formula in terms of Stanley's
\texorpdfstring{$g$}{g}-polynomials}\label{sec:polynomials}

To deduce the signature formula \eqref{sf} of the Introduction
from Theorem~\ref{thm1}, we recall Stanley's description of the
$h$-polynomial of $\Sigma$ in terms of the $g$-polynomials of
its cones.

For the zero cone, let $g_0(t)=1$. For a nonzero cone $\sigma$
of dimension $d_\sigma$, the polynomial $g_\sigma(t)$ is defined
recursively as the sum of the terms of degree strictly less than
$d_\sigma/2$ in
\[
 (1-t)\sum_{\tau\prec\sigma}
 (t-1)^{d_\sigma-1-d_\tau}g_\tau(t)
\]
(see \cite[Section~2, (3)--(4)]{Stanley}).

Stanley's $g$-polynomial $g_\sigma(t)$ has a geometric interpretation
in terms of the local intersection cohomology of $X=X_\Sigma$.
More precisely, as shown e.g.  by Denef--Loeser
\cite{DL} and Fieseler
\cite{Fie}, for $x_\sigma\in O_\sigma$ we have
\begin{equation}\label{eq8}
 g_\sigma(t)=\sum_{j\ge0}
 \dim_\Q\mathcal H^{2j}(\mathrm{IC}'_X)_{x_\sigma}\,t^j,
\end{equation}
and the odd stalk cohomology groups vanish.
Since Stanley's recursion for $g_\sigma(t)$ involves only the
face lattice of $\sigma$, the local intersection cohomology Betti
numbers of $X$ along $O_\sigma$ depend only on the combinatorial
type of $\sigma$, independently of the ambient fan $\Sigma$.

Applying \cite[Theorem~7.6]{dCMM} to the constant map
$X_\Sigma\to\mathrm{pt}$ and using \eqref{eq8} yields
Stanley's formula \cite[Section~2, (4)]{Stanley}
\begin{equation}\label{eq9}
 h_\Sigma(t)=\sum_{\sigma\in\Sigma}
 (t-1)^{n-d_\sigma}g_\sigma(t).
\end{equation}

Specializing \eqref{eq9} at $t=-1$ and applying
Theorem~\ref{thm1}, we obtain the signature formula
\eqref{sf} of the Introduction.

\begin{corollary}\label{cor1}
For every complete rational fan $\Sigma$ of dimension $n$,
the Goresky--MacPherson signature of $X_\Sigma$ is
\begin{equation}\label{eq10}
 \sgn(X_\Sigma)=\sum_{\sigma\in\Sigma}
 (-2)^{n-d_\sigma}g_\sigma(-1).
\end{equation}
\end{corollary}

\begin{example}\label{ex1} In this example we again assume that $f\colon\widehat X\to X$
is a projective toric resolution, so that $\widehat X$ is smooth
and $\mathrm{IC}'_{\widehat X}=\Q_{\widehat X}$. 
Suppose that $\widehat\Sigma$ is obtained from $\Sigma$ by
subdividing a single maximal cone $\sigma$, leaving its boundary
unchanged. Then $f$ is an isomorphism away from the torus fixed
point $x_\sigma$, so the only possible supports in \eqref{eq2}
are $X$ and $\{x_\sigma\}$. Taking stalk cohomology at $x_\sigma$
and applying proper base change, we obtain
\[
 H^{2j}(f^{-1}(x_\sigma);\Q)
 \simeq
 \mathcal H^{2j}(\mathrm{IC}'_X)_{x_\sigma}
 \oplus K_\sigma^{2j}.
\]
Hence, by \eqref{eq4} and \eqref{eq8}, the local $h$-polynomial
of the subdivision of $\sigma$ is
\[
 \lambda_{f,\sigma}(t)
 =\sum_{j\ge0}\dim_\Q H^{2j}(f^{-1}(x_\sigma);\Q)\,t^j
 -g_\sigma(t).
\]
Since $V(\sigma)=\{x_\sigma\}$ has signature $1$, the
signature formula \eqref{eq7} reduces in this case to
\[
 \begin{aligned}
 \sgn(\widehat X)-\sgn(X)
 &=\lambda_{f,\sigma}(-1)\\
 &=\sum_{j\ge0}(-1)^j\dim_\Q H^{2j}(f^{-1}(x_\sigma);\Q)
 -g_\sigma(-1).
 \end{aligned}
\]
For more general signature defect formulae, see also
\cite{CS} and \cite[Theorem~2.9 and Remark~2.11]{CMS}.
\end{example}


\end{document}